\documentclass[10pt]{amsart}

\usepackage{amsmath,amsthm,amsfonts,amscd,amssymb}
\usepackage{hyperref}
\usepackage{verbatim}
\usepackage{amssymb}
\usepackage{graphicx}
\usepackage{color}
\usepackage[shortlabels]{enumitem}
\usepackage{tikz}

\newtheorem{thm}{Theorem}[section]
\newtheorem{cor}[thm]{Corollary}
\newtheorem{lem}[thm]{Lemma}
\newtheorem{prop}[thm]{Proposition}

\theoremstyle{definition}

\theoremstyle{remark}
\newtheorem{rem}[thm]{Remark}
\newtheorem*{rem*}{Remark}

\begin{document}

\title{Commensurability of lattices in the plane}

\author{Maxwell Forst}
\author{Lenny Fukshansky}
\author{Evelyne Knight}

\address{Department of Mathematics and Systems Analysis, Aalto University, P.O. Box 11100, FI-00076 Aalto, Finland}
\email{maxwell.forst@aalto.fi}
\address{Department of Mathematics, 850 Columbia Avenue, Claremont McKenna College, Claremont, CA 91711, USA}
\email{lenny@cmc.edu}
\address{Department of Mathematics, University of Chicago, Eckhart Hall, 5734 S University Ave, Chicago IL, 60637, USA}
\email{evelynek@uchicago.edu}


\begin{abstract} 
Two lattices $L_1,L_2 \subset \mathbb R^2$ are \emph{commensurable} if some finite-index sublattice of $L_1$ is similar to a finite-index sublattice of $L_2$. We first show that each commensurability class is dense in the space of similarity classes of planar lattices, with an explicit bound on the index needed to approximate a given class to within $\varepsilon$. Focusing on the deep-hole lattice construction, we prove necessary and sufficient conditions for a lattice to be commensurable with its deep-hole lattice, implying that the lattice is virtually rectangular. Our main result is that commensurability of planar lattices is completely detected by angles: $L_1$ and $L_2$ are commensurable if and only if the sets of angles $\theta \in [0,\pi/2]$ that occur between pairs of linearly independent vectors of $L_1$ and of $L_2$ coincide. The proof rests on an arithmetic invariant of a lattice, the dimension over $\mathbb Q$ of the span of the entries of its Gram matrix, which takes the values $1,2,3$; the case $1$ is exactly the arithmetic lattices. We further investigate the structure of local sets of angles made by a fixed vector in the lattice in each of these cases. Commensurability classes of planar lattices correspond to isogeny classes of elliptic curves up to complex conjugation, and we comment on the implications of our results for the isogeny classes.
\end{abstract}

\maketitle
\tableofcontents

\def\A{{\mathcal A}}
\def\B{{\mathcal B}}
\def\C{{\mathcal C}}
\def\D{{\mathcal D}}
\def\F{{\mathcal F}}
\def\x{{\mathcal H}}
\def\I{{\mathcal I}}
\def\J{{\mathcal J}}
\def\K{{\mathcal K}}
\def\L{{\mathcal L}}
\def\M{{\mathcal M}}
\def\N{{\mathcal N}}
\def\O{{\mathcal O}}
\def\R{{\mathcal R}}
\def\s{{\mathcal S}}
\def\ss{{\mathfrak S}}
\def\V{{\mathcal V}}
\def\W{{\mathcal W}}
\def\X{{\mathcal X}}
\def\Y{{\mathcal Y}}
\def\H{{\mathcal H}}
\def\Z{{\mathcal Z}}
\def\OO{{\mathcal O}}
\def\BB{{\mathbb B}}
\def\cee{{\mathbb C}}
\def\EE{{\mathbb E}}
\def\Nn{{\mathbb N}}
\def\pee{{\mathbb P}}
\def\que{{\mathbb Q}}
\def\real{{\mathbb R}}
\def\zed{{\mathbb Z}}
\def\hyp{{\mathbb H}}
\def\aa{{\mathfrak a}}
\def\HH{{\mathfrak H}}
\def\qbar{{\overline{\mathbb Q}}}
\def\eps{{\varepsilon}}
\def\ahat{{\hat \alpha}}
\def\bhat{{\hat \beta}}
\def\gt{{\tilde \gamma}}
\def\h{{\tfrac12}}
\def\be{{\boldsymbol e}}
\def\bei{{\boldsymbol e_i}}
\def\bff{{\boldsymbol f}}
\def\ba{{\boldsymbol a}}
\def\bb{{\boldsymbol b}}
\def\bc{{\boldsymbol c}}
\def\bm{{\boldsymbol m}}
\def\bn{{\boldsymbol n}}
\def\bk{{\boldsymbol k}}
\def\bi{{\boldsymbol i}}
\def\bl{{\boldsymbol l}}
\def\bq{{\boldsymbol q}}
\def\bu{{\boldsymbol u}}
\def\bt{{\boldsymbol t}}
\def\bs{{\boldsymbol s}}
\def\bv{{\boldsymbol v}}
\def\bw{{\boldsymbol w}}
\def\bx{{\boldsymbol x}}
\def\bX{{\boldsymbol X}}
\def\bz{{\boldsymbol z}}
\def\bwy{{\boldsymbol y}}
\def\bY{{\boldsymbol Y}}
\def\bL{{\boldsymbol L}}
\def\baa{{\boldsymbol\alpha}}
\def\bbb{{\boldsymbol\beta}}
\def\bgg{{\boldsymbol\gamma}}
\def\btau{{\boldsymbol\tau}}
\def\bet{{\boldsymbol\eta}}
\def\bxi{{\boldsymbol\xi}}
\def\bo{{\boldsymbol 0}}
\def\bol{{\boldkey 1}_L}
\def\ep{\varepsilon}
\def\p{\boldsymbol\varphi}
\def\q{\boldsymbol\psi}
\def\rank{\operatorname{rank}}
\def\aut{\operatorname{Aut}}
\def\lcm{\operatorname{lcm}}
\def\sgn{\operatorname{sgn}}
\def\spn{\operatorname{span}}
\def\md{\operatorname{mod}}
\def\Norm{\operatorname{Norm}}
\def\dim{\operatorname{dim}}
\def\det{\operatorname{det}}
\def\Vol{\operatorname{Vol}}
\def\rk{\operatorname{rk}}
\def\Gal{\operatorname{Gal}}
\def\WR{\operatorname{WR}}
\def\WO{\operatorname{WO}}
\def\GL{\operatorname{GL}}
\def\SL{\operatorname{SL}}
\def\pr{\operatorname{pr}}
\def\Tr{\operatorname{Tr}}
\def\dd{\partial}
\def\itt{\operatorname{int}}
\def\Ar{\operatorname{Area}}
\def\Sq{\operatorname{Sq}}
\def\Aut{\operatorname{Aut}}
\def\ind{\operatorname{ind}}
\def\nint{\operatorname{nint}}
\def\frak{\operatorname{frac}}

\section{Introduction}
\label{intro}

Let $n \geq 2$ and $L_1,L_2 \subset \real^n$ be lattices of full rank, that is free discrete $\zed$-modules equipped with the usual Euclidean norm $\| \cdot \|$. Then $L_1$ and $L_2$ are said to be {\it similar}, denoted $L_1 \sim L_2$, if there exist $\alpha \in \real_{>0}$ and $U \in \O_n(\real)$ such that $L_2 = \alpha U L_1$, where $\O_n(\real)$ is the group of $n \times n$ real orthogonal transformations. We also say that $L_1$ and $L_2$ are {\it commensurable}, denoted $L_1 \simeq L_2$, if $L_1$ contains a finite-index sublattice similar to $L_2$\footnote{Commensurability is often defined by the condition that $L_1$ contains a rationally rescaled copy of $L_2$ as a finite-index sublattice (e.g.,~\cite{marcolli}); for our purposes, it is more convenient to make this definition up to similarity.}. Both of these are equivalence relations, and we will refer to the corresponding equivalence classes as similarity and commensurability classes, respectively. Each planar lattice $L$ is uniquely associated with an elliptic curve $\cee/L$. Since our similarities may include reflections, similarity of lattices corresponds to isomorphism of the corresponding elliptic curves up to complex conjugation, and commensurability of lattices to isogeny up to complex conjugation (see Section~\ref{fund_strip}).

The space $\L_n$ of all full-rank lattices in $\real^n$ can be identified with the set of orbits of $\GL_n(\real)$ under the action of the group $\GL_n(\zed)$ by right multiplication, i.e., $\L_n = \GL_n(\real) / \GL_n(\zed)$. The set $\s_n$ of all similarity classes of lattices in $\real^n$ is the set of all orbits of $\L_n$ under the action of the group $\real_{>0} \times \O_n(\real)$ by left multiplication, i.e., $\s_n = ( \real_{>0} \times \O_n(\real) ) \backslash \L_n$. By Lemma~\ref{rational2}(iii) below, two lattices $A\zed^n$ and $A'\zed^n$ with $A,A' \in \GL_n(\real)$ are commensurable if and only if $A' \in ( \real_{>0} \times \O_n(\real) )\, A\, \GL_n(\que)$. Hence, the set $\C_n$ of all commensurability classes of lattices in $\real^n$ is the double coset space 
\begin{equation}
\label{C_n}
\C_n = ( \real_{>0} \times \O_n(\real) ) \backslash \GL_n(\real) / \GL_n(\que).
\end{equation}
While there is a standard parameterization of $\s_2$ via points on the modular curve, explicitly describing $\C_n$ appears to be a difficult problem even for $n=2$. One immediate observation is that all {\it rational lattices} (i.e., contained in $\que^n$) are commensurable to each other. We discuss some basic properties of the commensurability relation in Section~\ref{basic}, in particular showing that {\it algebraic lattices} (i.e., free discrete $\zed$-modules of maximal rank contained in a number field under the Euclidean norm induced by the embeddings of the field) over the same number field are commensurable. A related notion of commensurability for two-dimensional $\que$-lattices has been extensively studied by A. Connes and M. Marcolli (see, for instance,~\cite{marcolli}).

The primary goal of this paper is to further discuss the two-dimensional situation from a more metric perspective. For a lattice $L \subset \real^2$, its {\it successive minima} $\lambda_1(L) \leq \lambda_2(L)$ are defined as
$$\lambda_k(L) = \min \left\{ t \in \real_{> 0} : \dim_{\real} \spn_{\real} (\BB_2(t) \cap L) \geq k \right\},$$
for $k=1,2$, where $\BB_2(t)$ is the closed ball of radius $t$ centered at the origin in $\real^2$. Then the corresponding linearly independent vectors $\bx_1,\bx_2 \in L$ with $\|\bx_1\| = \lambda_1(L)$, $\|\bx_2\| = \lambda_2(L)$ form a basis for $L$, called its {\it minimal basis}. Choosing $\pm \bx_1,\pm \bx_2$ if necessary, we can ensure that the angle $\theta$ between these vectors is in the interval $[\pi/3,\pi/2]$: this angle is an invariant of the lattice which we call the {\it angle} of $L$. 

There are three important classes of lattices in the plane we need to introduce. The lattice $L$ is called {\it well-rounded} (WR) if $\lambda_1 = \lambda_2$. Next, we say that a lattice $L \subset \real^2$ is {\it rectangular} if it contains an orthogonal basis $\bx,\bwy$. If this is the case, then the successive minima of $L$ are precisely the norms of these basis vectors. Further, we say that $L$ is {\it virtually WR} or {\it virtually rectangular} if it contains, respectively, a WR or rectangular sublattice of finite index. It has been shown in~\cite{kuhnlein} (Lemma~2.1) that a lattice is virtually rectangular if and only if it is virtually WR.

Now,  a {\it deep hole} of a lattice $L$ is a point in~$\real^2$ which is farthest away from the lattice. The distance from the origin to the nearest deep hole is the {\it covering radius} $\mu$ of $L$. There is a unique deep hole $\bz$ of $L$ contained in the triangle $T$ with vertices $\bo$ and the endpoints of the minimal basis vectors $\bx_1,\bx_2$: we call it the {\it fundamental deep hole} of $L$. Define the {\it deep-hole lattice} of $L$ to be
$$H(L) := \spn_{\zed} \{ \bx_1, \bz \}.$$
We will say that a lattice $M$ is a {\it deep-hole lattice} if there exists some $L$ such that $M=H(L)$ and $M$ is {\it virtually deep-hole} if it contains a finite-index deep-hole sublattice. The investigation of properties of deep-hole lattices and their connection to elliptic curves was initiated in~\cite{dp_hole}. All of these above-mentioned properties are preserved under similarity. Further, virtually WR, virtually rectangular, and virtually deep-hole lattices are commensurable with WR, rectangular, and deep-hole sublattices, respectively, that they contain. The space of similarity classes of lattices in $\real^2$ can be identified with a (partially) bounded strip $\F$ in the upper half-plane, as we discuss in Section~\ref{fund_strip}, and the boundary $\partial \F$ of $\F$ consists of three parts corresponding to WR, rectangular, and deep-hole lattices, respectively. We will write $\left< L \right> \in \F$ for the similarity class of a lattice $L \subset \real^2$, hence identifying it with a point in the region $\F$.

Suppose two lattices $L, M \subset \real^2$ are commensurable. Define their mutual {\it commensurability index} to be
\begin{eqnarray}
\label{ind_def}
\ind(L,M) & = & \min \left\{ [L:L'] : L' \subset L, L' \sim M \right\} \nonumber \\
& = & \min \left\{ [M:M'] : M' \subset M, M' \sim L \right\} = \ind(M,L).
\end{eqnarray}
The fact that $\ind(L,M) = \ind(M,L)$ is Lemma~\ref{ind_equal} which we prove in Section~\ref{fund_strip}. We want to emphasize that this is a 2-dimensional phenomenon: analogous commensurability indices $\ind(L,M)$ and $\ind(M,L)$ for lattices in higher dimensions are not necessarily equal (Remark~\ref{rem_ind}). Our first result, which we prove in Section~\ref{fund_strip}, asserts that each commensurability class is dense in the set of all similarity classes and provides an effective version of this statement in terms of a bound on the commensurability index.

\begin{thm} \label{dense} For each similarity class $\left< L \right> \in \F$, the set of similarity classes $\left< M \right> \in \F$ such that $L \simeq M$ is dense in $\F$. Additionally, for each $\left< L \right> \in \partial \F$, the set of similarity classes $\left< M \right> \in \partial \F$ such that $L \simeq M$ is dense in $\partial \F$. Further, for any $\left< M \right> \in \F$ and any $0 < \eps \leq 1/2$ there exists $\left< L' \right> \in \F$ such that $\left| \left< M \right> - \left< L' \right> \right| < \eps$, $L \simeq L'$ and 
$$\ind(L,L') \leq \frac{9 \max \{1,\beta(L)\}^2 \left( 1 + \beta(L) + 2\beta(M) \right)}{\beta(L)\, \eps^2},$$
where $\beta(L) = \frac{\det(L)}{\lambda_1(L)^2}$.
\end{thm}

\noindent
As we discuss in Section~\ref{fund_strip} (Remark~\ref{ind_isogeny-1}), the statement of Theorem~\ref{dense} can also be formulated in terms of the isogenies of the elliptic curves corresponding to the lattices in question. In particular, Theorem~\ref{dense} states that each commensurability class of lattices in the plane (respectively, isogeny class of elliptic curves) is everywhere dense in the set of all similarity classes of planar lattices (respectively, isomorphism classes of elliptic curves).

It follows from Theorem~\ref{dense} that similarity classes on any part of the boundary are commensurable to infinitely many similarity classes on all parts of the boundary. In fact, there are similarity classes not necessarily on the boundary that are commensurable to the boundary ones: these are precisely the virtually rectangular classes, the full description of which is given by Theorem~1.4 of~\cite{vr}. As a result, these lattices are commensurable to {\it some} deep-hole lattices but not necessarily to {\it their own} deep-hole lattices. A lattice being commensurable to its own deep-hole lattice is a more delicate property which we consider next.
\medskip

A lattice $L \subset \real^n$ is called {\it integral} if $\|\bx\|^2 \in \zed$ for every $\bx \in L$; $L$ is called {\it arithmetic} if it is similar to an integral lattice. Integral (and hence, arithmetic) lattices are especially important in the theory of Euclidean lattices for the many important geometric, optimization and number-theoretic properties they have (see~\cite{conway_sloane} and~\cite{martinet} for details). Similarity classes of planar arithmetic lattices are parameterized by quadratic irrationalities, which correspond to the so-called CM (or Heegner) points on the modular curve where they are equidistributed in an appropriately-defined sense (see the seminal paper~\cite{duke} of W. Duke). Another special property of arithmetic lattices in the plane has to do with commensurability.

\begin{thm} \label{arith_dp} Let $L \subset \real^2$ be a lattice with angle $\theta \in [\pi/3,\pi/2]$ and successive minima $\lambda_1 \leq \lambda_2$. Then $L \simeq H(L)$ if and only if $L$ satisfies one of the following properties:

\begin{enumerate}

\item $L$ is arithmetic, i.e., $\frac{\lambda_2^2}{\lambda_1^2}, \frac{\lambda_2}{\lambda_1} \cos \theta \in \que$,

\item $L$ is rectangular, i.e. $\theta = \frac{\pi}{2}$,

\item $\frac{\lambda_2^2 - \lambda_1^2}{\lambda_1 (\lambda_1 - \lambda_2 \cos \theta)} \in \que$, which includes the case of $L$ being WR, 

\item $\theta \neq \frac{\pi}{2}$ and $\frac{\lambda_2}{\lambda_1 \cos \theta} \in \que$.

\end{enumerate}
\end{thm}

\noindent
A standard arithmeticity criterion for planar lattices is given in Lemma~\ref{lem_arith}. We prove Theorem~\ref{arith_dp} in Section~\ref{deep_hole}, where we also show that the conditions of Theorem~\ref{arith_dp} imply that the lattice $L$ is virtually rectangular but the converse is not true.
\smallskip

Most importantly, we want to address the commensurability relation from the standpoint of the angle distribution in a lattice and emphasize a unique property of arithmetic lattices in this context. For a lattice $L \subset \real^2$, define its {\it angle set} to be
\begin{equation}
\label{angle_set_def}
\A(L) = \left\{ \theta(\bx,\bwy) : \bx, \bwy \in L \setminus \{\bo\} \right\},
\end{equation}
where $\theta(\bx,\bwy)$ is the unique value of the angle between vectors $\pm \bx, \pm \bwy$ that lies in the interval $[0,\pi/2]$. For a fixed nonzero vector $\bx \in L$, define the {\it local angle set} of~$\bx$,
$$\A(L,\bx) = \left\{ \theta(\bx,\bwy) : \bwy \in L \setminus \{\bo\} \right\},$$
to be the set of all angles that $\bx$ makes with other nonzero vectors in $L$. Notice, for example, that
$$\A(\zed^2) = \left\{ \theta \in [0,\pi/2) : \tan \theta \in \que \right\} \cup \left\{ \frac{\pi}{2} \right\} = \A(\zed^2,\bx)$$
for any $\bx \in \zed^2 \setminus \{\bo\}$ (see Theorem~1.3 of~\cite{yamamoto}; this also follows from Theorem~\ref{thm_local}(1) below). On the other hand, take $L = \spn_{\zed} \{ \bx,\bwy \}$, where
$$\bx = \begin{pmatrix} 1 \\ 0 \end{pmatrix},\ \bwy = \begin{pmatrix} 1/2 \\ \pi \end{pmatrix}.$$
Then $\pi/2 \in \A(L)$ since $\bx$ and $2\bwy - \bx$ are orthogonal; however, $\bwy$ does not make the angle $\pi/2$ with any other vector in $L$. It is therefore natural to ask what lattices $L$ have the property
\begin{equation}
\label{angle_prop}
\A(L,\bx) = \A(L)\ \forall \bx \in L \setminus \{\bo\}.
\end{equation}
When this property is satisfied, we say that $L$ has all of its angles {\it locally representable}. Here is our main result.

\begin{thm} \label{angles} Two lattices $L_1,L_2 \subset \real^2$ are commensurable if and only if $\A(L_1) = \A(L_2)$. Further, a lattice has all of its angles locally representable if and only if it is arithmetic.
\end{thm}

\noindent
We prove Theorem~\ref{angles} in Sections~\ref{arithmetic} and~\ref{local}. Our proof rests on the careful analysis of the situation based on the rational dimension of a Gram matrix of a lattice; this is an invariant of the commensurability class of a given lattice. We further investigate local angle sets of planar lattices in Section~\ref{local}, explicitly describing  the conceptually different situations depending on this rational dimension in Theorem~\ref{thm_local}. Finally, in Section~\ref{elliptic} we interpret our results on angle sets in terms of elliptic curves and their isogenies. We are now ready to proceed.
\bigskip

\section{Basic properties}
\label{basic}

We start with a few general simple observations.

\begin{lem} \label{int} If $L_1 \cap L_2$ is a lattice of the same rank as $L_1,L_2$, then $L_1 \simeq L_2$.
\end{lem}

\proof
Since $L_1 \cap L_2 \subseteq L_1,L_2$ has the same rank as $L_1,L_2$, it has finite indices $d_1,d_2$ in both of these lattices. Hence, $d_1L_1 \subseteq L_1 \cap L_2 \subseteq L_2$ and analogously $d_2L_2 \subseteq L_1 \cap L_2 \subseteq L_1$. Therefore the two lattices are commensurable.
\endproof

\begin{cor} \label{rational1} Let $L_1, L_2 \subseteq \que^n$ be lattices of rank $n$. Then $L_1 \simeq L_2$.
\end{cor}

\proof
Rational lattices of the same rank intersect in a sublattice of the same rank.
\endproof

\begin{cor} \label{int-1} Full-rank lattices $L_1, L_2 \subset \real^n$ are commensurable if and only if $L_1 \cap \alpha U L_2$ is also a full-rank lattice for some $\alpha \in \real_{>0}$ and $U \in \O_n(\real)$.
\end{cor}

\proof
If $L_1 \cap \alpha U L_2$ is a full-rank lattice, then $L_1 \simeq \alpha U L_2$ by Lemma~\ref{int}, and $\alpha U L_2 \sim L_2$; hence, $L_1 \simeq L_2$.

If $L_1 \simeq L_2$, then there exist $\alpha \in \real_{>0}$ and $U \in \O_n(\real)$ such that $\alpha U L_2 \subseteq L_1$ and $[L_1 : \alpha U L_2] < \infty$; hence, $L_1 \cap \alpha U L_2$ is a lattice of the same rank as $L_1$.
\endproof

\begin{lem} \label{rational2} Let $L_1 = A_1\zed^n$ and $L_2 = A_2\zed^n$ be lattices of full rank in $\real^n$, where $A_1,A_2 \in \GL_n(\real)$, and let $G_i = A_i^{\top}A_i$ be the corresponding Gram matrices. The following are equivalent:
\begin{enumerate}[(i)]
\item $L_1 \simeq L_2$;
\item $\spn_{\que} L_1 = \spn_{\que} \alpha U L_2$ for some $\alpha \in \real_{>0}$ and $U \in \O_n(\real)$;
\item $A_2 = \alpha U A_1 B$ for some $\alpha \in \real_{>0}$, $U \in \O_n(\real)$ and $B \in \GL_n(\que)$;
\item $G_2 = \beta B^{\top} G_1 B$ for some $\beta \in \real_{>0}$ and $B \in \GL_n(\que)$.
\end{enumerate}
\end{lem}

\proof
(i) $\Rightarrow$ (ii): If $L_1 \simeq L_2$, then there exist $\alpha \in \real_{>0}$ and $U \in \O_n(\real)$ such that $\alpha U L_2$ is a finite-index sublattice of $L_1$, which implies that $\spn_{\que} L_1 = \spn_{\que} \alpha U L_2$. 
\smallskip

(ii) $\Rightarrow$ (i): Assume that $V := \spn_{\que} L_1 = \spn_{\que} \alpha U L_2$ for some $\alpha \in \real_{>0}$ and $U \in \O_n(\real)$. Then $L_1$ and $\alpha U L_2$ are both lattices of full rank in the rational space $V$. Hence, $L_1 \cap \alpha U L_2$ must be a lattice of the same rank in $V$. Thus $L_1 \simeq \alpha U L_2$ by Lemma~\ref{int}, and since $\alpha U L_2 \sim L_2$, we have $L_1 \simeq L_2$.
\smallskip

(ii) $\Leftrightarrow$ (iii): Since $\spn_{\que} L_i = A_i\que^n$, condition (ii) says that $\alpha U A_2 \que^n = A_1 \que^n$, i.e., $\alpha U A_2 = A_1 C$ for some $C \in \GL_n(\que)$. This is (iii) with $\alpha^{-1}$, $U^{-1}$ and $B = C$ in place of $\alpha$, $U$ and $B$, and the argument reverses.
\smallskip

(iii) $\Rightarrow$ (iv): We have $G_2 = A_2^{\top}A_2 = \alpha^2 B^{\top}A_1^{\top}U^{\top}UA_1B = \alpha^2 B^{\top} G_1 B$.
\smallskip

(iv) $\Rightarrow$ (iii): Put $\alpha = \sqrt{\beta}$ and $U = A_2(\alpha A_1 B)^{-1}$. Since $G_2 = (\alpha A_1B)^{\top}(\alpha A_1B)$, we get
$$U^{\top}U = \left( (\alpha A_1B)^{-1} \right)^{\top} G_2\, (\alpha A_1B)^{-1} = I,$$
so $U \in \O_n(\real)$ and $A_2 = \alpha U A_1 B$.
\endproof

A number field $K$ of degree $n \geq 1$ is a Euclidean space with the Euclidean inner product induced by its embeddings:
$$\left< \beta, \gamma \right> = \sum_{j=1}^n \sigma_j(\beta)\, \overline{\sigma_j(\gamma)},$$
for $\beta, \gamma \in K$, where $\sigma_1,\dots,\sigma_n : K \to \cee$ are embeddings of $K$; when $K$ is totally real or a CM field, this is the trace form $\Tr_K(\beta \bar{\gamma})$. Then free $\zed$-modules in $K$ are Euclidean lattices with respect to this inner product. With this in mind, we have the following observation.

\begin{cor} \label{nf_module} Let $K$ be a number field of degree $n \geq 1$, and let $L_1, L_2$ be two free $\zed$-modules of rank $n$ contained in $K$. Then $L_1 \simeq L_2$. In other words, all free $\zed$-modules of rank $n$ contained in $K$, including the ring of integers $\O_K$ and all (fractional) ideals are in the same commensurability class.
\end{cor}

\proof
There exist rational integers $d_1,d_2$ such that $d_1L_1, d_2L_2 \subseteq \O_K$. Since $d_1L_1, d_2L_2$ are free $\zed$-submodules of $\O_K$ of rank $n$, which is equal to the rank of $\O_K$ as a free $\zed$-module, they must intersect in a free $\zed$-module of rank~$n$.
\endproof
\bigskip

\section{Lattices in the fundamental strip}
\label{fund_strip}

In this section we prove Theorem~\ref{dense}. Let us first set up the standard parameterization of similarity classes of planar lattices following, e.g., \cite{dp_hole}.  Let $\hyp = \{ \tau = a+bi : b > 0 \} \subset \cee$ be the upper half-plane, and let
$$\D := \{ \tau = a + bi \in \hyp : -1/2 < a \leq 1/2, |\tau| \geq 1 \}.$$
Let
$$\F := \{ \tau = a + bi \in \hyp : 0 \leq a \leq 1/2, |\tau| \geq 1 \},$$
so, loosely speaking, $\F$ is ``half" of $\D$. Every point $\tau = a + bi \in \F$ can be identified with a lattice
\begin{equation}
\label{Ltau}
\Lambda_{\tau} := \begin{pmatrix} 1 & a \\ 0 & b \end{pmatrix} \zed^2
\end{equation}
in $\real^2$; formula~\eqref{Ltau} makes sense for every $\tau = a+bi \in \hyp$, and we use the notation $\Lambda_{\tau}$ in this generality. Then our lattice $L$ described above is similar to $L' = \frac{1}{\lambda_1} L$, and, rotating if necessary, we can ensure that the image of $\bx_1$ under this similarity coincides with $\be_1 := \begin{pmatrix} 1 \\ 0 \end{pmatrix}$. Then the image $\bx'_2$ of $\bx_2$ must have its first coordinate between $0$ and $1/2$, since otherwise $\pm (\bx'_2 - \be_1) \in L$ would be a shorter vector than $\bx'_2$ and still linearly independent with $\be_1$. Furthermore, reflecting over $\be_1$, if necessary, we can assume that $\bx'_2$ has a positive second coordinate. In other words, every planar lattice $L$ is similar to a  lattice of the form $\Lambda_{\tau}$ for some $\tau \in \F$, and it is a well-known fact that it is similar to {\it precisely one} such lattice; we will say that this similarity class is {\it represented} by $\tau$. Hence, $\F$ can be thought of as the space of similarity classes of lattices in~$\real^2$.

On the other hand, the full domain $\D$ can be viewed as the space of isomorphism classes of elliptic curves: a point $\tau$ corresponds to the isomorphism class of the elliptic curve given by the complex torus $E_{\tau} := \cee/\Lambda_{\tau}$, where we are identifying $\cee$ with $\real^2$ and thinking of $\Lambda_{\tau}$ (the {\it period lattice} of the elliptic curve) as $\spn_{\zed} \{1,\tau\} \subset \cee$. This being said, while the lattices $\Lambda_{\tau}$ and $\Lambda_{-\bar{\tau}}$ are similar (they differ by a reflection), the corresponding elliptic curves need not be isomorphic: instead, the two elliptic curves have conjugate $j$-invariants, since $j(-\bar{\tau}) = \overline{j(\tau)}$  (here $j$ is Klein's modular $j$-function; see~\cite{silverman} for details), so they are isomorphic if and only if $j(\tau) \in \real$. The connections between properties of elliptic curves and their period lattices have been studied in~\cite{arithmetic}, \cite{vr} and~\cite{dp_hole}.

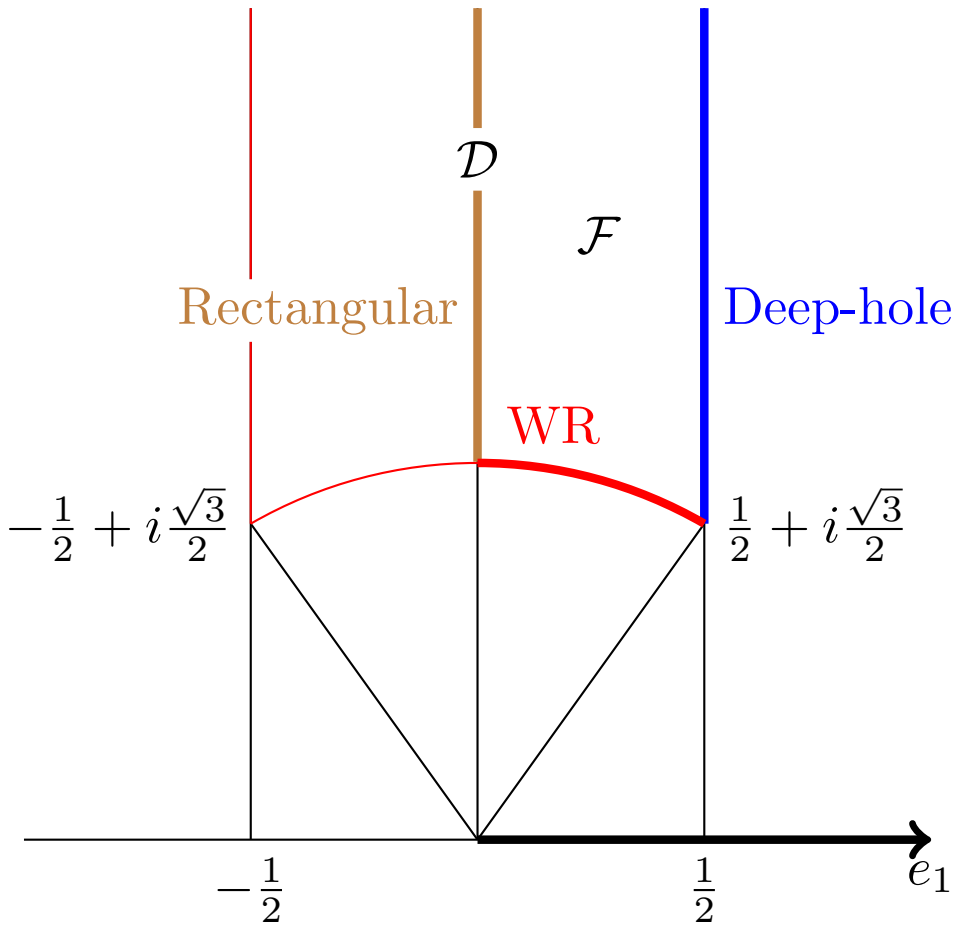
\begin{figure}
    \centering
    \begin{tikzpicture}
      \draw (0,0.5)-- (0,6);
      \draw (-3,0.5)--(3,0.5);

      \draw  (1.5,6)-- (1.5,0.5)node[anchor= north]{\(\frac{1}{2}\)};
      \draw  (-1.5,6)-- (-1.5,0.5)node[anchor= north]{\(-\frac{1}{2}\)};

      \draw (0.8, 4.5)node{$\F$};

      \draw (0,0.5)--(1.5,2.59) node[anchor=west]{\(\frac{1}{2}+ i\frac{\sqrt{3}}{2}\)};
      \draw (0,0.5)--(-1.5,2.59) node[anchor=east]{\(-\frac{1}{2}+ i\frac{\sqrt{3}}{2}\)};
      
      \draw[red] (1.5, 2.59) arc (60:120:3);
      \draw[red] (-1.5,2.59) -- (-1.5, 6);

      \draw[ultra thick, ->](0,0.5) -- (3,0.5) node[anchor=north]{\(e_1\)};

      \draw[ultra thick, brown] (0,3)--(0,6.);
      \filldraw[white] (-1,3.8) rectangle (-1.8,4.2);
      \draw[brown] (0, 4) node[anchor=east]{Rectangular};

      \filldraw[white] (-0.2, 4.8) rectangle (0.2, 5.2);
      \draw (0, 5)node{$\D$};

      \draw[ultra thick, blue] (1.5,2.59)--(1.5,6);
      \draw[blue] (1.5, 4) node[anchor=west]{Deep-hole};
    
      \draw[ultra thick, red] (1.5,2.59) arc (60:90:3);
      \draw[red] (0.5, 3) node[anchor=south]{WR};
    \end{tikzpicture}
\caption{Space of similarity classes of lattices in $\real^2$ and isomorphism classes of elliptic curves.}\label{fig:domain}
\end{figure}

The boundary of $\F$ has particular significance: this is precisely the part of the fundamental domain $\F$ that is mapped bijectively onto the real numbers by the modular function $j$, which induces a holomorphic bijection from $\D$, with the usual identification of boundary points, onto $\cee$. Here $j$ is normalized so that $j(e^{\pi i/3}) = 0$ and $j(i) = 1$, i.e.\ it is $1/1728$ times the $j$-invariant of~\cite{silverman}. Specifically, the boundary of $\F$ is given by $\partial \F = \F_1 \cup \F_2 \cup \F_3$, where
\begin{eqnarray}
\label{bnd}
\F_1 & = & \left\{ 1/2 + it : t \in \real, t \geq \sqrt{3}/2 \right\}, \nonumber\\ 
\F_2 & = & \left\{ e^{i\theta} : \theta \in [\pi/3,\pi/2] \right\},\nonumber \\
\F_3 & = & \left\{ it : t \in \real, t \geq 1 \right\},
\end{eqnarray}
and $j$ maps $\F_1$ bijectively onto the interval $(-\infty,0]$, $\F_2$ onto $[0,1]$, and $\F_3$ onto $[1,\infty)$. In terms of lattices, $\F_3$ corresponds to rectangular similarity classes, $\F_2$ to WR, and $\F_1$ to deep-hole (see Figure~\ref{fig:domain}). Notice in particular that WR and deep-hole similarity classes are uniquely determined by the lattice angle.

Our goal here is to show that these three boundary segments are connected by the commensurability relation. In particular, the second statement of Theorem~\ref{dense} follows immediately from the following result; the first statement follows from Proposition~\ref{ind_approx} below.

\begin{prop} \label{bnd_com} Let $\tau \in \partial \F$. Then the set of $\tau' \in \partial \F$ such that $\Lambda_{\tau} \simeq \Lambda_{\tau'}$ is dense in $\partial \F$.
\end{prop}

\proof
Let $i=1,3$. First, let us prove that for every $\tau \in \F_i$ the set of $\tau'$ in the same $\F_i$ so that $\Lambda_{\tau} \simeq \Lambda_{\tau'}$ is dense in it. Suppose $\tau = bi \in \F_3$, then $\Lambda_{\tau} \simeq \Lambda_{\tau'}$ for any $\tau' = \alpha \tau \in \F_3$, where $\alpha \in \que$. Since $\F_3 = \{ \alpha bi : \alpha \in \real, \alpha b \geq 1 \}$, the set $\{ \alpha \tau : \alpha \in  \que, \alpha b \geq 1 \}$ is dense in $\F_3$. Next, suppose $\tau = \frac{1}{2} + bi \in \F_1$, then $\Lambda_{\tau} \simeq \Lambda_{\tau'}$ for any $\tau' = \frac{1}{2} + \alpha bi \in \F_1$, where $\alpha \in \que$, since
$$\begin{pmatrix} 1 & \frac{1}{2} \\ 0 & b \end{pmatrix} \begin{pmatrix} 1 & \frac{1-\alpha}{2} \\ 0 & \alpha \end{pmatrix} = \begin{pmatrix} 1 & \frac{1}{2} \\ 0 & \alpha b \end{pmatrix}.$$
Since $\F_1 = \{ \frac{1}{2} + \alpha bi : \alpha \in \real, \alpha b \geq \sqrt{3}/2 \}$, the set $\{ \frac{1}{2} + \alpha bi : \alpha \in \que, \alpha b \geq \sqrt{3}/2 \}$ is dense in $\F_1$.

Now, for $\tau = \frac{1}{2} + bi \in \F_1$ let $\tau' = 2bi \in \F_3$ and notice that $\Lambda_{\tau} \simeq \Lambda_{\tau'}$, since
\begin{equation}
\label{com_rect}
\begin{pmatrix} 1 & \frac{1}{2} \\ 0 & b \end{pmatrix} \begin{pmatrix} 1 & -1 \\ 0 & 2 \end{pmatrix} = \begin{pmatrix} 1 & 0 \\ 0 & 2b \end{pmatrix}.
\end{equation}
This means that for each $\tau \in \F_3$ the set of $\tau' \in \F_1$ such that $\Lambda_{\tau} \simeq \Lambda_{\tau'}$ is dense in $\F_1$, and vice versa: given $\tau = ci \in \F_3$, choose $\alpha \in \que$ with $\alpha c \geq \sqrt{3}$; then $\Lambda_{\tau} \simeq \Lambda_{\alpha\tau}$, and $\alpha\tau = 2bi$ with $\frac{1}{2} + bi \in \F_1$, so we can apply~\eqref{com_rect} and the density within $\F_1$ established above.

To finish the proof it is sufficient to show that for every $\tau \in \F_3$ the set of $\tau' \in \F_2$ such that $\Lambda_{\tau} \simeq \Lambda_{\tau'}$ is dense in $\F_2$, and vice versa. Fix $\tau = bi \in \F_3$. First notice that every $\tau' \in \F_2$ is of the form $\tau' = e^{i \theta} = \cos \theta + i \sin \theta$ for the appropriate angle $\theta \in [\pi/3,\pi/2]$, which is precisely the lattice angle of $\Lambda_{\tau'}$. Thus, we only need to show that the set
$$\left\{ \cos \theta : \Lambda_{\tau} \simeq \Lambda_{e^{i\theta}} \right\}$$
is dense in the set $\{ \cos \theta : \theta \in [\pi/3,\pi/2] \} = [0,1/2]$. Let $s,t \in \zed$ and notice that
$$\bw_{\pm} := \begin{pmatrix} s \\ \pm tb \end{pmatrix} \in \Lambda_{\tau}$$
are vectors of equal Euclidean norm $\sqrt{ s^2+b^2t^2}$. The angle $\nu$ between these two vectors satisfies
$$\cos \nu = \frac{s^2-b^2t^2}{s^2+b^2t^2},$$
and if $| \cos \nu | \leq 1/2$, then $L_{\tau}(s,t) = \spn_{\zed} \{ \bw_+, \bw_- \}$ is a WR lattice with angle $\nu$ which is commensurable to $\Lambda_{\tau}$. Now, fix $\theta \in [\pi/3,\pi/2]$ and let $\Lambda_{e^{i\theta}}$ be the corresponding WR lattice in $\F_2$. Let us write $\gamma = \cos \theta$. Given $0 < \eps < 1/2$, we want to choose $s,t$ such that
$$| \cos \nu - \gamma | = \left| \frac{s^2-b^2t^2}{s^2+b^2t^2} - \gamma \right| < \eps,$$
which can be rewritten as
$$-\eps (s^2+b^2t^2) < (s^2-b^2t^2) - \gamma(s^2+b^2t^2) < \eps (s^2+b^2t^2).$$
This implies that
$$b\ \sqrt{ \frac{1+\gamma-\eps}{1-\gamma+\eps} } < \frac{s}{t} < b\ \sqrt{ \frac{1+\gamma+\eps}{1-\gamma-\eps} },$$
and there are infinitely many integers $s,t$ satisfying this condition. Since $\cos \nu$ increases with $s/t$, we may moreover take $s/t \leq b\sqrt{(1+\gamma)/(1-\gamma)}$, so that 
$$\gamma - \eps < \cos \nu \leq \gamma \leq 1/2.$$
As $\gamma - \eps > -1/2$, we get $|\cos \nu| \leq 1/2$, so $L_{\tau}(s,t)$ is a WR lattice, and its angle $\theta'$ satisfies 
$$|\cos \theta' - \gamma| = \left| |\cos \nu| - \gamma \right| \leq |\cos \nu - \gamma| < \eps.$$

In the reverse direction, suppose $\tau = a+bi \in \F_2$. Then for any $s,t \in \zed_{>0}$,
$$L_{\tau}(s,t) = \begin{pmatrix} s(1-a) & t(1+a) \\ -sb & tb \end{pmatrix} \zed^2$$
is a rectangular sublattice of $\Lambda_{\tau}$. Choose $s$ and $t$ so that
$$\left\| \begin{pmatrix} s(1-a) \\ -sb \end{pmatrix} \right\|^2 = 2 s^2 (1-a) \leq  2t^2 (1+a) = \left\| \begin{pmatrix}  t(1+a) \\ tb \end{pmatrix} \right\|^2,$$
i.e. 
$$\frac{s}{t} \leq \sqrt{ \frac{1+a}{1-a} } = \frac{b}{1-a}.$$ 
Then the similarity class of $L_{\tau}(s,t)$ is represented by $\Lambda_{\tau'}$, where 
$$\tau' = \left( \frac{bt}{(1-a)s} \right) i.$$
Since we can write $\F_3 = \left\{ \alpha \left( \frac{bi}{1-a} \right) : \alpha \in \real, \alpha \geq (1-a)/b \right\}$, the set 
$$\left\{ (t/s) \left( \frac{bi}{1-a} \right) : t/s \in \que, t/s \geq (1-a)/b \right\}$$ 
is dense in $\F_3$. This completes the proof.
\endproof
\medskip

It is helpful to view commensurability of lattices in $\real^2$ in terms of the corresponding elliptic curves. Given two elliptic curves, $E$ and $E'$ a morphism $\phi : E \to E'$ between them such that $\phi(0) = 0$ and $\phi(E) \neq \{ 0 \}$ is called an {\it isogeny}. An isogeny is always surjective and has a finite kernel, the order of which is called the {\it degree} of the isogeny, denoted $\deg \phi$. If an isogeny $E \to E'$ exists, then there also exists the dual isogeny $E' \to E$ of the same degree such that their composition is simply the multiplication-by-$\deg \phi$ map, and hence the curves are called {\it isogenous}: this is an equivalence relation. An isomorphism of elliptic curves is an injective isogeny. Now, an isogeny $\phi : \cee/L \to \cee/L'$ is induced by multiplication by some $\alpha \in \cee^{\times}$ with $\alpha L \subseteq L'$, and its degree is precisely the index $[L' : \alpha L]$. Multiplication by $\alpha$ is a rotation composed with a dilation, so $\alpha L \sim L$. Conversely, a similarity of the plane is $z \mapsto \alpha z$ or $z \mapsto \alpha \bar{z}$ for some $\alpha \in \cee^{\times}$, depending on whether it preserves or reverses orientation. Hence, $L \simeq L'$ if and only if $\cee/L'$ is isogenous to $\cee/L$ or to its complex conjugate $\cee/\bar{L}$, where $\overline{L} = \{\bar z : z \in L\}$ is the reflection of $L$ in the real axis; note that $\overline{\Lambda_\tau} = \Lambda_{-\bar\tau}$. Thus, commensurability classes of lattices correspond to isogeny classes of elliptic curves up to complex conjugation (see \cite{silverman} for a detailed exposition of the properties of elliptic curves and isogenies between them).
\medskip

We now look at the commensurability index of a pair of lattices as defined in~\eqref{ind_def}.

\begin{lem} \label{ind_equal} Let $L, M \subset \real^2$ such that $L \simeq M$. Then $\ind(L,M) = \ind(M,L)$.
\end{lem}

\proof
Let $L' \subset L$ be a sublattice such that $L' \sim M$ and $d := [L:L'] = \ind(L,M)$. Then $L' = \alpha U M$ for some $\alpha \in \real_{>0}$ and $U \in \O_2(\real)$. Then $\frac{1}{\alpha} L'$ is a sublattice of $\frac{1}{\alpha} L$ which is isometric to $M$ and 
$$d = [L:L'] = \left[ \frac{1}{\alpha} L : \frac{1}{\alpha} L' \right].$$
Then $d \left( \frac{1}{\alpha} L \right) \subset \frac{1}{\alpha} L'$, and hence, $M$ contains a sublattice $M'$ isometric to $d \left( \frac{1}{\alpha} L \right)$. Hence,
\begin{eqnarray*}
\ind(M,L) & \leq & [M:M'] = \left[ \frac{1}{\alpha} L' : d \left( \frac{1}{\alpha} L \right) \right] = \frac{ \det \left( d \left( \frac{1}{\alpha} L \right) \right) }{ \det \left( \frac{1}{\alpha} L' \right)} \\
& = & \frac{ d^2 \det (L) }{\det (L')} = \frac{d^2}{[L:L']} = d = \ind(L,M).
\end{eqnarray*}
Arguing analogously in the opposite direction, we obtain $\ind(L,M) \leq \ind(M,L)$, and hence, the two indices are equal.
\endproof

\begin{rem} \label{rem_ind} The result of Lemma~\ref{ind_equal} does not hold for dimensions $n > 2$. For instance, let $L = \zed^3$ and $M = \operatorname{diag}(2,1,1)\zed^3$. Then $\ind(L,M) = 2$, since $M$ is not similar to $\zed^3$. On the other hand, a sublattice of $M$ similar to $\zed^3$ has an orthogonal basis of integer vectors of common squared norm $k \in \zed$, so its determinant $k^{3/2}$ is an integer only if $k = m^2$ is a perfect square, and its index in $M$ is $m^3/2$. Hence, $\ind(M,L) = 4$, attained by $2\zed^3 \subset M$. In general, the argument of Lemma~\ref{ind_equal} only gives $\ind(M,L) \leq \ind(L,M)^{n-1}$ in $\real^n$. 
\end{rem}

\begin{rem} \label{ind_isogeny} Let $E = \cee/L$ and $E' = \cee/L'$ be elliptic curves with commensurable period lattices, and let $\bar{E}' = \cee/\overline{L'}$ be the complex conjugate of $E'$. A sublattice of $L$ similar to $L'$ is of the form $\alpha L'$ or $\alpha \overline{L'}$ with $\alpha \in \cee^{\times}$, and it corresponds to an isogeny $E' \to E$ or $\bar{E}' \to E$ of degree equal to its index in $L$. Hence, $\ind(L,L')$ is the minimal degree of an isogeny $E' \to E$ or $\bar{E}' \to E$. In particular, if $j(E') \in \real$, so that $\bar{E}' \cong E'$, then $\ind(L,L')$ is the minimal degree of an isogeny $E' \to E$. This restriction is necessary: for $\tau = \frac{1}{3} + \pi i$ the lattices $\Lambda_{\tau}$ and $\Lambda_{-\bar{\tau}}$ are similar, so $\ind(\Lambda_{\tau},\Lambda_{-\bar{\tau}}) = 1$, while $E_{\tau}$ and $E_{-\bar{\tau}}$ are not isomorphic since $j(\tau) \notin \real$. The equality $\ind(L,L') = \ind(L',L)$ corresponds to the fact that an isogeny and its dual have equal degrees.
\end{rem}

\begin{prop} \label{ind_approx} Let $\tau_1 = a_1 + b_1 i,\  \tau_2 = a_2 + b_2 i\in \F$. For any $0 < \eps \leq 1/2$ there exists $\tau_0 \in \F$ such that $\left| \tau_2 - \tau_0 \right| < \eps$, $\Lambda_{\tau_1} \simeq \Lambda_{\tau_0}$ and 
\begin{equation}
\label{ind_bnd}
\ind(\Lambda_{\tau_1},\Lambda_{\tau_0}) \leq \frac{9 \max\{1,b_1\}^2 (1+b_1+2b_2)}{b_1 \eps^2}.
\end{equation}
\end{prop}

\proof
Let $r = \eps/3$. First we move $\tau_2$ slightly into the interior of $\F$: put
$$a'_2 = \min \left\{ \max \{a_2,r\}, \tfrac{1}{2}-r \right\},\quad b'_2 = \max \left\{ b_2, \sqrt{(1+r)^2-a_2'^2} \right\},\quad \tau'_2 = a'_2 + b'_2 i.$$
Then $r \leq a'_2 \leq \frac12 - r$ and $|\tau'_2| \geq 1+r$, so the disc of radius $r$ around $\tau'_2$ is contained in $\F$. Also $|a'_2-a_2| \leq r$, and if $b'_2>b_2$ then, using $a_2^2+b_2^2 \geq 1$,
$$b_2'^2 - b_2^2 \leq (1+r)^2 - a_2'^2 - (1-a_2^2) = 2r + r^2 + (a_2^2 - a_2'^2) \leq 3r.$$
The last inequality holds because $a_2^2-a_2'^2 \leq r-r^2$: this difference is $0$ if $a_2 \in \left[ r,\frac{1}{2}-r \right]$, negative if $a_2 < r$, and equals $(a_2-a_2')(a_2+a_2') \leq r\,(1-r)$ if $a_2>\frac12-r$, since $a_2\le\frac12$ and $a_2'=\frac12-r$.
Thus, $0 \leq b'_2 - b_2 \leq 3r/(b'_2+b_2) \leq \sqrt{3}\, r$, since $b_2 \geq \sqrt{3}/2$ on $\F$. Hence, 
$$|\tau'_2 - \tau_2| \leq 2r \text{ and } b'_2 \leq b_2 + \frac12.$$
Therefore, it suffices to find $\tau_0$ with $|\tau_0 - \tau'_2| < r$, since then $\tau_0 \in \F$ and 
$$|\tau_0 - \tau_2| < 3r = \eps.$$

Let $p/t, s/t \in \que$ so that $\tau_0 = \left( \frac{p}{t} + \frac{s}{t} a_1 \right) + \frac{s}{t} b_1i \in \F$, then
$$\Lambda_{\tau_0} = \begin{pmatrix} 1 & a_1 \\ 0 & b_1 \end{pmatrix} \begin{pmatrix} 1 & \frac{p}{t} \\ 0 & \frac{s}{t} \end{pmatrix} \zed^2 \simeq \Lambda_{\tau_1}.$$
In fact, $t \Lambda_{\tau_0} \subseteq \Lambda_{\tau_1}$, and so
\begin{equation}
\label{ind_ineq}
\ind(\Lambda_{\tau_1},\Lambda_{\tau_0}) \leq \det \left( t \begin{pmatrix} 1 & \frac{p}{t} \\ 0 & \frac{s}{t} \end{pmatrix} \right) = ts.
\end{equation}
Now, given $\eps > 0$, we want to find $p/t,s/t \in \que$ so that
$$|\tau'_2 - \tau_0| = \left\{ \left( \frac{p}{t} + \frac{s}{t} a_1 - a'_2 \right)^2 + \left( \frac{s}{t} b_1 - b'_2 \right)^2 \right\}^{1/2} < r.$$
To accomplish this, we can require that
\begin{equation}
\label{ind_ineq-1}
\left| \frac{s}{t} b_1 - b'_2 \right| < \frac{r}{\sqrt{2}} \text{ and } \left| \frac{p}{t} + \frac{s}{t} a_1 - a'_2 \right| < \frac{r}{\sqrt{2}}.
\end{equation}
Let $B = \max\{1,b_1\}/\sqrt{2}$ and put
$$t = \left[ \frac{B}{r} \right] + 1,\ s = \nint \left( \frac{t b'_2}{b_1} \right),\ p = \nint \left(t a'_2 - s a_1 \right),$$
where $[\ ]$ stands for the integer part function and $\nint(\ )$ for the nearest integer function. Then 
$$\left| \frac{s}{t} b_1 - b'_2 \right| \leq \frac{b_1}{2t} < \frac{r}{\sqrt{2}} \text{ and } \left| \frac{p}{t} + \frac{s}{t} a_1 - a'_2 \right| \leq \frac{1}{2t} < \frac{r}{\sqrt{2}},$$
since $t > B/r \geq \max\{b_1,1\}/(\sqrt{2} r)$. This is~\eqref{ind_ineq-1}. Furthermore, $\frac{tb'_2}{b_1} > \frac{b'_2}{\sqrt{2} r} > \frac{1}{2}$, so $s \geq 1$. Finally, $r \leq 1/6 < B$ gives 
$$t \leq \frac{B}{r} + 1 \leq \frac{2B}{r} \text{ and }s \leq \frac{tb'_2}{b_1} + \frac{1}{2} \leq t \left( \frac{b'_2}{b_1} + \frac{1}{2} \right).$$ 
Hence, by~\eqref{ind_ineq}
$$\ind(\Lambda_{\tau_1},\Lambda_{\tau_0}) \leq ts \leq t^2 \left( \frac{b'_2}{b_1} + \frac12 \right) \leq \frac{4B^2}{r^2} \left( \frac{b'_2}{b_1} + \frac12 \right) = \frac{9 \max\{1,b_1\}^2}{\eps^2} \left( \frac{2 b'_2}{b_1} + 1 \right),$$
which is at most the right-hand side of~\eqref{ind_bnd} since $b'_2 \leq b_2 + \frac12$.
\endproof

\begin{rem} \label{ind_isogeny-1} The statement of Proposition~\ref{ind_approx} can be reformulated to say that for each $\tau_1, \tau_2 \in \F$ and $0 < \eps \leq 1/2$ there exists $\tau_0 \in \F$ with $\left| \tau_2 - \tau_0 \right| < \eps$ so that the curves $E_{\tau_1}$ and $E_{\tau_0}$ are isogenous with an isogeny whose degree is bounded as in~\eqref{ind_bnd}. Indeed, in the proof of Proposition~\ref{ind_approx} we have $t\Lambda_{\tau_0} = \zed t + \zed(p + s\tau_1) \subseteq \Lambda_{\tau_1}$ with index $ts$, so multiplication by $t$ induces an isogeny $E_{\tau_0} \to E_{\tau_1}$ of degree $ts$, and no reflection is involved. Moreover, the set 
$$\left\{ \frac{p}{t} + \frac{s}{t}\tau_1 : p,s,t \in \zed,\ s,t > 0 \right\} = \que + \left( \que_{>0} \right) \tau_1$$
is dense in the upper half-plane $\hyp$, so every isogeny class of elliptic curves is dense in the space $\D$ of isomorphism classes, including the points of $\D$ with negative real part.
\end{rem}

\proof[Proof of Theorem~\ref{dense}] Suppose a lattice $L$ is in the similarity class represented by $\Lambda_{\tau}$ for some $\tau = a+bi$. Then
$$L = \alpha U \begin{pmatrix} 1 & a \\ 0 & b \end{pmatrix} \zed^2,$$
for some $\alpha \in \real_{>0}$ and $U \in \O_2(\real)$. Then
$$\det(L) = \alpha^2 b = \lambda_1(L)^2 b.$$
Combining this observation with Propositions~\ref{bnd_com} and~\ref{ind_approx} yields the result.
\endproof

Finally, we include here a well-known criterion for a lattice to be arithmetic (see, e.g.,~\cite{kuhnlein}, \cite{arithmetic}).

\begin{lem} \label{lem_arith}
A lattice $L \subset \real^2$ is arithmetic if and only if $L \sim \Lambda_{\tau}$ with $\tau = a+bi \in \F$ such that $a,b^2 \in \que$. 
\end{lem}
\bigskip

\section{Deep-hole lattices}
\label{deep_hole}

In this section we focus further on the deep-hole lattices proving Theorem~\ref{arith_dp}. We split this theorem into two directions.

\begin{prop} \label{dp_two} Suppose that $L \simeq H(L)$. Then $L$ satisfies one of the conditions of Theorem~\ref{arith_dp}.
\end{prop}

\proof 
Let $\Lambda_{\tau}$ with $\tau = a+bi \in \F$ be the representative of the similarity class of $L$, and let $H(L)$ be similar to $\Lambda_{\tau'}$. Then Theorem~1.2 of~\cite{dp_hole} implies that
\begin{equation}
\label{tau-prime}
\tau' = \frac{1}{2} + \left( \frac{a^2+b^2-a}{2b} \right) i = \frac{\tau(1-\bar{\tau})}{\tau - \bar{\tau}},
\end{equation}
where $\tau'$ corresponds to the fundamental deep hole of $\Lambda_{\tau}$. The last equality in~\eqref{tau-prime} holds since $\tau \neq \bar{\tau}$: for $\tau \in \F$, $b \neq 0$.
\smallskip

Since $L \simeq H(L)$, we have $\Lambda_{\tau} \simeq \Lambda_{\tau'}$. Observe that $\Lambda_{\tau} \simeq \Lambda_{\tau'}$ if and only if there exists a linear fractional transformation
$$\gamma(z) = \frac{pz + q}{sz + t}$$
with rational coefficients $p,q,s,t$ such that $\begin{pmatrix} p & q \\ s & t \end{pmatrix} \in \GL_2(\que)$ and $\gamma(\tau) = \tau'$. Indeed, if $\gamma(\tau) = \tau'$, then $(s\tau+t)(\que+\que \tau') = \que+\que\tau$, so Lemma~\ref{rational2}(ii) applies. Conversely, Lemma~\ref{rational2}(ii) gives $\que+\que\tau = \mu(\que+\que\tau')$ or $\que+\que\tau = \mu(\que+\que\overline{\tau'})$ for some $\mu \in \cee^{\times}$. The second case occurs when the orthogonal transformation in Lemma~\ref{rational2} is a reflection, and since $\overline{\tau'} = 1-\tau'$, both coincide; writing $1$ and $\tau'$ in terms of $1$ and $\tau$ gives $\gamma$. Then we have
\begin{equation}
\label{tauprime}
\tau' = \frac{\tau(1-\bar{\tau})}{\tau - \bar{\tau}} = \gamma(\tau) = \frac{p\tau + q}{s\tau + t}.
\end{equation}
Rewriting~\eqref{tauprime} as $\tau(1-\bar\tau)(s\tau+t)=(p\tau+q)(\tau-\bar\tau)$ and using $\tau(1-\bar\tau)=\tau - |\tau|^2$ and $\tau-\bar\tau=2bi$, we have 
\begin{equation}
\label{tauprime1}
(\tau - |\tau|^2)(s\tau+t)=2bi\,(p\tau+q).
\end{equation}
Keeping in mind that $\tau^2=a^2-b^2+2abi$ and separating~\eqref{tauprime1} into equalities of real and imaginary parts, we obtain
$$s(a^2-b^2)+ta- s|\tau|^2a - t |\tau|^2 = -2pb^2,\ 2sa + t- s|\tau|^2 = 2(pa+q).$$
The second of these equations is
\begin{equation}
\label{tauprime2}
s |\tau|^2 = 2(s-p)a+(t-2q).
\end{equation}
Substituting $b^2 = |\tau|^2 - a^2$ into the first equation, we get 
\begin{equation}
\label{tauprime3}
2(s-p)a^2 + ta - s |\tau|^2 a+(2p-s-t) |\tau|^2 = 0.
\end{equation}
Multiplying~\eqref{tauprime2} by $a$ and subtracting from~\eqref{tauprime3} yields
\begin{equation}
\label{tauprime4}
(2p-s-t) |\tau|^2 = -2qa.
\end{equation}
These steps are reversible, so for rational numbers $p,q,s,t$ such that $pt-qs \neq 0$,
\begin{equation}
\label{rat_eq}
\gamma(\tau) = \tau' \Longleftrightarrow \text{ \eqref{tauprime2}, \eqref{tauprime4} hold}.
\end{equation}
Notice that~\eqref{tauprime2} and~\eqref{tauprime4} are $\que$-linear relations between $1,a$ and $|\tau|^2$; in particular:
\begin{equation}
\label{rational}
a, |\tau|^2 \in \que\ \Longrightarrow\ b^2 = |\tau|^2 - a^2 \in \que,
\end{equation}
and thus \(a, |\tau|^2 \in \que\) implies that condition (1) of Theorem~\ref{arith_dp} holds. We use this fact below. We now consider four different cases, distinguished by the values of the rational coefficients $s$ and $q$.
\smallskip

{\it Case 1:} Suppose that $s = q = 0$, then we must have $pt \neq 0$, since the matrix of $\gamma(z)$ is nonsingular. In this case,~\eqref{tauprime4} implies that $2p = t$ and so~\eqref{tauprime2} gives $a=1$. However, $\tau \in \F$, which means $0 \leq a \leq 1/2$, so this is not possible.

{\it Case 2:} Suppose that $s = 0$, $q \neq 0$, then we must have $p \neq 0$ and
$$a = \frac{t-2q}{2p} \in \que,$$
by~\eqref{tauprime2}. If $2p-t \neq 0$, then $|\tau|^2 \in \que$ by~\eqref{tauprime4}, and so condition (1) of Theorem~\ref{arith_dp} holds, by~\eqref{rational} (i.e., the lattice is arithmetic). If $2p = t$, then~\eqref{tauprime4} implies that $2qa=0$, and so $a=0$; this means that condition~(2) of Theorem~\ref{arith_dp} holds (i.e., the lattice is rectangular).

{\it Case 3:} Suppose that $s \neq 0$, $q = 0$, then $2p-s-t = 0$ by~\eqref{tauprime4}. Hence, $2p=s+t$, and substituting it into~\eqref{tauprime2}, we obtain $s |\tau|^2 = (s-t)a +t$, which gives $s(|\tau|^2-1) = (s-t)(a-1)$. This means that
$$\frac{|\tau|^2-1}{1-a} = \frac{t-s}{s} \in \que.$$
On the other hand, notice that the ratio of successive minima $\lambda_2/\lambda_1$ and the angle $\theta$ are invariants of the similarity class. Since $\lambda_1(\Lambda_{\tau}) = 1$ and $\lambda_2(\Lambda_{\tau}) = |\tau|$, we have $\lambda_2/\lambda_1 = |\tau|$, and thus
$$|\tau|^2 = \frac{\lambda_2^2}{\lambda_1^2},\ a = \frac{\lambda_2}{\lambda_1} \cos \theta,$$
we can write
$$\frac{t-s}{s} = \frac{|\tau|^2-1}{1-a} = \frac{\frac{\lambda_2^2}{\lambda_1^2} - 1}{1 - \frac{\lambda_2}{\lambda_1} \cos \theta} = \frac{\lambda_2^2 - \lambda_1^2}{\lambda_1(\lambda_1 - \lambda_2 \cos \theta)} \in \que,$$
which is condition (3) of Theorem~\ref{arith_dp}. In particular, the lattice is WR if and only if $\lambda_1 = \lambda_2$, which makes the above quantity equal to~$0$.

{\it Case 4:} Suppose that $s,q \neq 0$, then~\eqref{tauprime4} gives
$$\frac{a}{|\tau|^2} = - \frac{2p-s-t}{2q} \in \que.$$
If $2p-s-t = 0$, then we must have $a=0$, and so condition~(2) of Theorem~\ref{arith_dp} holds (i.e., the lattice is rectangular). If $2p-s-t \neq 0$, then $a \neq 0$, meaning that $\theta \neq \pi/2$, and
$$- \frac{2q}{2p-s-t} = \frac{|\tau|^2}{a} = \frac{\lambda_2^2/\lambda_1^2}{(\lambda_2/\lambda_1) \cos \theta} = \frac{\lambda_2}{\lambda_1 \cos \theta} \in \que,$$
which is condition (4) of Theorem~\ref{arith_dp}. This completes the proof.
\endproof

\begin{prop} \label{dp_one} Suppose that $L \subset \real^2$ satisfies one of the conditions of Theorem~\ref{arith_dp}. Then $L \simeq H(L)$.
\end{prop}

\proof
Let the similarity class of $L$ be represented by $\Lambda_\tau$ for some $\tau=a+bi \in \F$, and let $\tau'$ be given by~\eqref{tau-prime}, so that $H(L)$ is similar to $\Lambda_{\tau'}$. By the equivalence~\eqref{rat_eq} in the proof of Proposition~\ref{dp_two}, it suffices to find rational numbers $p,q,s,t$ with $pt-qs\ne0$ for which~\eqref{tauprime2} and~\eqref{tauprime4} hold; then $\gamma(\tau)=\tau'$ and $\Lambda_\tau\simeq\Lambda_{\tau'}$. Recall that
$$|\tau|^2 = \frac{\lambda_2^2}{\lambda_1^2},\ a = \frac{\lambda_2}{\lambda_1} \cos \theta,\  0 \leq a \leq \frac{1}{2},\ |\tau|^2 \geq 1.$$
We now consider conditions of Theorem~\ref{arith_dp} one by one.
\smallskip

{\it Condition (1):} We have $a,|\tau|^2 \in \que$, and hence, $b^2 = |\tau|^2-a^2 \in \que$. Take
$$(p,q,s,t)=\left( |\tau|^2-a, b^2-a(|\tau|^2-a), 0, 2b^2 \right),$$
so $pt-qs = 2b^2(|\tau|^2-a) > 0$, since $|\tau|^2 \geq 1 > a$. Then~\eqref{tauprime2} reads 
$$0 = -2pa+t-2q = -2(|\tau|^2-a)a + 2b^2 - 2(b^2-a(|\tau|^2-a)),$$
which is true. Further, \eqref{tauprime4} reads $(2p-t)|\tau|^2 = -2qa$, which also holds with our choice of $p,q,t$.

{\it Condition (2):} Since $\theta = \pi/2$, we must have $a=0$. Take $(p,q,s,t) = (1,1,0,2)$, then $pt-qs = 2$. One readily checks that~\eqref{tauprime2} and~\eqref{tauprime4} hold.

{\it Condition (3):} Let
$$r:=\frac{|\tau|^2-1}{1-a}=\frac{\lambda_2^2-\lambda_1^2}{\lambda_1(\lambda_1-\lambda_2\cos\theta)}\in \que,$$
so $r \geq 0$. Take $(p,q,s,t)=(2+r,\,0,\,2,\,2+2r)$, so $pt-qs=(2+r)(2+2r)>0$. Then $q=0$ and $2p-s-t=0$, so~\eqref{tauprime4} holds, and~\eqref{tauprime2} reads $2|\tau|^2=-2ra+2+2r$, i.e.\ $|\tau|^2-1=r(1-a)$, which is the definition of $r$. Notice that $r=0$ is precisely the WR case.

{\it Condition (4):} Since $\theta \neq \pi/2$, we have $a\ne0$, and
$$r:=\frac{|\tau|^2}{a}=\frac{\lambda_2}{\lambda_1\cos\theta} \in \que.$$
Further, $r \geq 2$ since $|\tau|^2 \geq 1$ and $0 < a \leq \frac{1}{2}$. Take $(p,q,s,t)=(2-r,\,-r,\,2,\,-2r)$, so $pt-qs=2r(r-1)>0$. Then $t-2q=0$ and $2(s-p)=2r$, so~\eqref{tauprime2} reads $2|\tau|^2=2ra$. Further, $2p-s-t=2$, $-2q=2r$, so~\eqref{tauprime4} reads $2|\tau|^2=2ra$ as well. Both are the definition of $r$.

In each case considered above, we have $\gamma(\tau) = \tau'$ by~\eqref{rat_eq}, so $L \simeq H(L)$. This completes the proof.
\endproof

\proof[Proof of Theorem~\ref{arith_dp}] The theorem follows by combining Propositions~\ref{dp_two} and~\ref{dp_one}.
\endproof

We also note that only virtually rectangular lattices can be commensurable to their deep-hole lattices.

\begin{cor} \label{dp_vr} Suppose a lattice $L \subset \real^2$ is commensurable with its deep-hole lattice $H(L)$. Then $L$ is virtually rectangular.
\end{cor}

\proof
Let $L \simeq H(L)$, then $H(L)$ is similar to $\Lambda_{\tau}$ for some $\tau = \frac{1}{2} + bi \in \F_1$ or $\tau \in \F_2$, as in~\eqref{bnd} (this follows from Theorem~1.2 of~\cite{dp_hole}). If $\tau \in \F_1$, then $H(L)$ is commensurable with a rectangular lattice, by~\eqref{com_rect}, and thus $H(L)$ is virtually rectangular. If $\tau \in \F_2$, then $H(L)$ is WR, and hence is virtually rectangular (Lemma~2.1~\cite{kuhnlein}). Since $L$ is commensurable with $H(L)$, $L$ must also be virtually rectangular.
\endproof

\begin{rem} \label{vr_dp} The converse of Corollary~\ref{dp_vr} is not true. For example, if $\tau = 1/3+i\pi$ the lattice~$\Lambda_{\tau}$ is virtually rectangular but is not commensurable with its deep-hole lattice: all of the conditions (1) through (4) of Theorem~\ref{arith_dp} fail, while $1$ and $3\tau - 1 = 3\pi i$ are orthogonal.
\end{rem}

Finally, we include an observation on the order of the fundamental deep hole of a lattice $L \subset \real^2$ as an element of the quotient group~$\real^2/L$. The situations when this order is finite are described in Theorem~4.3 of~\cite{lf_max} where a bound on this order is also given.

\begin{prop} \label{order} Let $L \subset \real^2$ be a lattice with a minimal basis $\bx_1,\bx_2$ and the fundamental deep hole $\bz$. Let $H(L) = \spn_{\zed} \{ \bx_1,\bz \}$ be its deep-hole lattice. Let $m$ be the order of $\bz$ as an element of the quotient group $\real^2/L$. Then
$$m = [ H(L) : H(L) \cap L].$$
\end{prop}

\proof
First suppose $m < \infty$. Since $m$ is the order of $\bz$ as an element of the quotient group $\real^2/L$, we have $m\bz \in L$ and $m$ is the smallest positive integer for which this is true. Then
\begin{equation}
\label{m_index}
m = \min \left\{ k \in \zed_{>0} : \spn_{\zed} \{ \bx_1, k \bz \} \subseteq H(L) \cap L \right\}.
\end{equation}
Since $\spn_{\zed} \{ \bx_1, m \bz \} \subseteq H(L) \cap L$,
$$m = [ H(L) : \spn_{\zed} \{ \bx_1, m \bz \} ] \geq [ H(L) : H(L) \cap L].$$
Suppose this inequality is strict, and let $d = [ H(L) : H(L) \cap L] < m$. Then $dH(L) \subseteq L$, meaning that $d\bz \in L$. Hence, $\spn_{\zed} \{ \bx_1, d \bz \} \subseteq H(L) \cap L$, which contradicts~\eqref{m_index}. Thus $m=d$.

Now, assume that $m = \infty$. Then no integer multiple of $\bz$ is in $L$, and hence $H(L) \cap L$ is a sublattice of rank one. Thus, it has infinite index in $H(L)$.
\endproof
\bigskip

\section{Angle sets of lattices}
\label{arithmetic}

In this section, we prove the first part of Theorem~\ref{angles}. First, we show that commensurability classes in the plane are uniquely determined by the sets of all possible angles of a lattice. Given a lattice $L \subset \real^2$, recall that $\A(L)$ as defined in~\eqref{angle_set_def} is its angle set. The angle set of a lattice is preserved under similarity, and it is easy to see that it is also preserved under commensurability. The more delicate fact is that angle sets determine commensurability classes. To prove this, we start with some additional notation and auxiliary lemmas.

For a lattice $L\subset\real^2$ and a basis $\bx,\bwy$ of $L$ with $D := \det L = \det (\bx\ \bwy) > 0$, we write
\begin{equation}
\label{Gram_choice}
G=\begin{pmatrix}g_1&g_2\\ g_2&g_3\end{pmatrix}=\begin{pmatrix}\|\bx\|^2&\bx\cdot\bwy\\ \bx\cdot\bwy&\|\bwy\|^2\end{pmatrix}
\end{equation}
for its Gram matrix. The Gram matrix of any other basis has entries which are integer combinations of $g_1,g_2,g_3$ and vice versa, and a similarity multiplies all of them by one positive constant. Hence, the {\it rational dimension}
$$\delta(L)=\dim_{\que}\spn_{\que}\{g_1,g_2,g_3\}\in\{1,2,3\}$$
is an invariant of the similarity class of $L$. In fact, $\delta$ is the same for commensurable lattices (see also~\cite{kuhnlein}, Section~2): by Lemma~\ref{rational2}(iv), Gram matrices $G_1$, $G_2$ of commensurable lattices satisfy $G_2 = \beta B^{\top}G_1B$ with $\beta \in \real_{>0}$ and $B \in \GL_2(\que)$, so the $\que$-span of the entries of $G_2$ is $\beta$ times the $\que$-span of the entries of $G_1$.

Every lattice is similar to some $\Lambda_{\tau}$ as defined in \eqref{Ltau} with $\tau=a+bi$, $b>0$; here $\tau$ need not lie in $\F$. We will write $\Lambda_{\tau} = \zed + \zed\tau$ and think of $1$, $\tau$ as a basis for this lattice, so that $D = b$. The corresponding Gram matrix is
$$G_{\tau} = \begin{pmatrix}1&a\\ a&|\tau|^2\end{pmatrix},$$
i.e., $(g_1,g_2,g_3) = (1,a,|\tau|^2)$, and hence $\delta(\Lambda_{\tau}) = \dim_{\que} \spn_{\que} \{ 1, a, |\tau|^2 \}$. It follows immediately from Lemma~\ref{lem_arith} that $L$ is arithmetic if and only if $\delta(L)=1$. For a vector $\bxi = (\xi_1,\xi_2,\xi_3) \in \que^3$, let $C(\bxi)=\begin{pmatrix}\xi_1&\xi_2/2\\ \xi_2/2&\xi_3\end{pmatrix}$ and define
$$Q(\bxi)=\xi_2^2-4\xi_1\xi_3,\ \Omega=\{\bxi \in \que^3: Q(\bxi)=1\}.$$
Notice that $Q(\bxi) = -4\det C(\bxi)$ is the discriminant of the rational binary quadratic form $\bx^{\top} C(\bxi) \bx$, thus $\Omega$ is the set of all vectors $\bxi$ giving rise to such forms with discriminant $1$. Since $1$ is an integer square, all such forms are decomposable over~$\que$.
For a symmetric matrix $G=\begin{pmatrix}g_1&g_2\\ g_2&g_3\end{pmatrix}$, define 
$$\langle \bxi,G\rangle := \Tr(C(\bxi)G) = \xi_1g_1+\xi_2g_2+\xi_3g_3,$$
and put
$$f_\tau(\bxi)=\frac{\langle\bxi,G_\tau\rangle}{b}=\frac{\xi_1+\xi_2a+\xi_3|\tau|^2}{b}.$$
Notice that $\Omega=-\Omega$ and $f_\tau$ is $\que$-linear.

\begin{rem} \label{kuhn} The rational dimension $\delta(L)$ is the invariant $\delta$ of~\cite{kuhnlein} (Section~2) and the discriminant of the relation among $1$, $a$, and $|\tau|^2$ in the case $\delta(\Lambda_{\tau}) = 2$ is K\"uhnlein's ``strange invariant" $\sigma$.
\end{rem}

\begin{lem} \label{lem_B}
$\A(\Lambda_{\tau_1}) = \A(\Lambda_{\tau_2})$ if and only if $f_{\tau_1}(\Omega) = f_{\tau_2}(\Omega)$.
\end{lem}

\proof
For each $\tau = a+bi$, $b > 0$, define $V_{\tau} = \spn_{\que} \Lambda_{\tau}$. Then each $\bu \in V_{\tau}$ is of the form $\bu = \alpha \bz$ for some $\alpha \in \que$ and $\bz \in \Lambda_{\tau}$, hence $\A(\Lambda_{\tau})$ is equal to the set of angles between lines in $V_{\tau}$. Since $0$ is contained in $\A(\Lambda_{\tau})$ for every $\tau$, we only deal with nonzero angles below. Let us write $u_1,u_2 \in \que$ for the coordinates of $\bu \in V_{\tau}$ with respect to the basis $1$, $\tau$, so $\bu = u_1 + u_2 \tau$. Let $\theta \in \A(\Lambda_{\tau})$ and let $\bu,\bv \in V_{\tau}$ be linearly independent vectors so that the angle $\theta(\bu,\bv) = \theta$ (replacing $\bv$ by $-\bv$ if necessary ensures that their inner product is nonnegative). Then their inner product is
$$\left< \bu, \bv \right> = (u_1,u_2)\ G_{\tau}\ (v_1,v_2)^{\top} = \|\bu\| \|\bv\| \cos \theta.$$
Let us also define $\Delta(\bu,\bv) = \det \begin{pmatrix} u_1 & v_1 \\ u_2 & v_2 \end{pmatrix}$. Then the norm of their cross-product~is
$$\| \bu \times \bv \| = b \left| \Delta(\bu,\bv) \right| = \|\bu\| \|\bv\| \sin \theta.$$
We can then compute
\begin{equation}
\label{cot_bxi}
\cot \theta = \frac{(u_1,u_2)\ G_{\tau}\ (v_1,v_2)^{\top}}{b \left| \Delta(\bu,\bv) \right|} = |f_{\tau}(\bxi)|,
\end{equation}
where
\begin{equation}
\label{bxi}
\bxi = \frac{1}{\Delta(\bu,\bv)} \left( u_1v_1,u_1v_2+u_2v_1, u_2v_2 \right) \in \Omega.
\end{equation}
Thus, for every $\theta \in \A(\Lambda_{\tau})$ there is a $\bxi \in \Omega$ such that $\cot \theta = |f_{\tau}(\bxi)|$.

Arguing in the reverse direction, suppose that $\bxi \in \Omega$. Then the corresponding binary rational quadratic form $\bx^{\top} C(\bxi) \bx$ has discriminant $1$, thus factors over $\que$ as 
$$\bx^{\top} C(\bxi) \bx = (px_1+qx_2)(rx_1+sx_2)$$
with $ps-qr=\pm1$. Setting $u_1=p, u_2 = q, v_1 = r, v_2 = s$, one easily checks that $\pm \bxi$ is given by~\eqref{bxi}. Since $\cot$ is an injective function on the interval $(0,\pi/2]$ and $|f_{\tau}(\bxi)| = |f_{\tau}(-\bxi)|$, the angle $\theta(\bu,\bv) = \cot^{-1} |f_{\tau}(\bxi)|$ satisfies $\cot \theta(\bu,\bv) = |f_{\tau}(\bxi)|$.

The statement of the lemma follows by putting these observations together.
\endproof

\medskip
\noindent
The next two lemmas are used in the proof that equal angle sets imply commensurability. Recall that $Q(\bxi)=\xi_2^2-4\xi_1\xi_3 = -4 \det C(\bxi)$ and $\Omega=\{\bxi\in\que^3 : Q(\bxi)=1\}$.

\begin{lem} \label{lem_C} The following statements are true:
\begin{enumerate}[(a)]
\item The set $\Omega$ spans $\que^3$, and every polynomial with rational coefficients that vanishes on $\Omega$ vanishes on the entire surface $\{\bz \in \cee^3 : Q(\bz) = 1 \}$.

\item For $B \in \GL_2(\que)$ define $\rho(B) \in \GL_3(\que)$ by the condition
$$C(\rho(B)\bxi) = \frac{1}{\det B} \left( BC(\bxi)B^{\top} \right).$$
Then the linear maps $M : \que^3\to\que^3$ such that $Q(M\bxi) = Q(\bxi)$ for every $\bxi \in \que^3$ are precisely $\pm \rho(B)$ for $B \in \GL_2(\que)$, and
$$\left< \bxi,B^{\top}GB \right> = (\det B) \left< \rho(B)\bxi,G \right>$$
for every $2 \times 2$ symmetric matrix $G$.

\item If $\bxi \in \que^3 \setminus \{\bo\}$ satisfies $f_{\tau}(\bxi)=0$, then $Q(\bxi)>0$.
\end{enumerate}
\end{lem}

\proof
(a) Fix $\sigma \in \que^{\times}$ and for each $t \in \que$, define
$$\bxi_{\sigma}(t) = \left( \frac{t-1}{2 \sigma}, t, \frac{\sigma(t+1)}{2} \right),$$
then for each such point $Q(\bxi_{\sigma}(t)) = 1$, and hence each such $\bxi_{\sigma}(t) \in \Omega$. Taking, e.g., 
$$(0,1,0),\ (1,1,0),\ (0,1,1) \in \Omega$$
we see that $\spn_{\que} \Omega= \que^3$. A polynomial vanishing on $\Omega$ vanishes on infinitely many distinct lines defined by $\bxi_{\sigma}(t)$ as above and contained in the irreducible quadric $\{ Q(\bz) = 1 : \bz \in \cee^3 \}$, hence it must vanish on the entire surface: otherwise its zero set in the quadric is a curve of bounded degree, which contains only finitely many lines.
\smallskip

(b) From the definition of $\rho(B)$ it follows that $\det C(\rho(B)\bxi) = \det C(\bxi)$, and thus $Q(\rho(B) \bxi) = Q(\bxi)$. This means that 
$$\rho(B) \in \O(Q) := \left\{ M \in \GL_3(\que) : Q(M\bxi) = Q(\bxi)\ \forall\ \bxi \in \que^3 \right\}.$$
Further, one easily checks from the definition that $\rho(B_1B_2) = \rho(B_1) \rho(B_2)$, so $\rho$ is a group homomorphism and therefore, $\rho(\GL_2(\que)) \leq \O(Q)$. The classical Cartan-Dieudonn\'e theorem (see, e.g., Theorem 5.4 on p.15 of~\cite{scharlau}) implies that the group $\O(Q)$ is generated by reflections, where each reflection is of the form
$$M_{\bxi} = \frac{1}{Q(\bxi)}
\begin{pmatrix}
 \xi_2^2 & -2\xi_1\xi_2 & 4\xi_1^2 \\
 4\xi_2\xi_3 & -\xi_2^2-4\xi_1\xi_3 & 4\xi_1\xi_2 \\
 4\xi_3^2 & -2\xi_2\xi_3 & \xi_2^2
\end{pmatrix},$$
for some vector $\bxi = (\xi_1,\xi_2,\xi_3) \in \que^3$ such that $Q(\bxi) = \xi_2^2-4\xi_1\xi_3 \neq 0$; we refer to a vector $\bxi$ like this as {\it $Q$-anisotropic}. For such a vector $\bxi$, take
$$B_{\xi}=\begin{pmatrix}\xi_2&-2\xi_1\\ 2\xi_3&-\xi_2\end{pmatrix},\ \det B_\xi = -Q(\xi) \neq 0,$$
and observe that $M_{\bxi} = -\rho(B_{\bxi})$. Hence, every element $M \in \O(Q)$ is of the form
$$M = (-1)^k \rho(B_{\bxi_1}) \cdots \rho(B_{\bxi_k}),$$
for some $k \geq 0$ and $Q$-anisotropic vectors $\bxi_1,\dots,\bxi_k \in \que^3$. Then let 
$$B = B_{\bxi_1} \cdots B_{\bxi_k} \in \GL_2(\que),$$
so we have $M = \pm \rho(B)$. Finally, for any $2 \times 2$ symmetric matrix $G$,
\begin{eqnarray*}
\left< \bxi,B^{\top}GB \right> & = & \Tr(C(\bxi)B^{\top}GB) = \Tr(BC(\bxi)B^{\top}G) \\
& = & (\det B) \Tr(C(\rho(B)\bxi)G) = (\det B) \left< \rho(B)\bxi,G \right>.
\end{eqnarray*} 
\smallskip

(c) Assume that $\bxi \in \que^3 \setminus \{\bo\}$ is such that $f_{\tau}(\bxi) = 0$, then we must have
$$\left< \bxi, G_{\tau} \right> = \xi_1 + \xi_2 a + \xi_3 |\tau|^2 = 0,$$
so $\xi_1 = -\xi_2 a - \xi_3 (a^2+b^2)$. Then
$$Q(\bxi) = \xi_2^2 - 4\xi_1\xi_3 = \xi_2^2 + 4a\xi_2\xi_3 + 4 \xi_3^2 (a^2+b^2) = (\xi_2 + 2a\xi_3)^2 + 4b^2\xi_3^2 > 0,$$
since otherwise $\xi_3 = 0$ and $\xi_2 = 0$, hence also $\xi_1 = 0$, contradicting $\bxi \neq \bo$.
\endproof

\begin{lem} \label{lem_D} Let us write
$$Q(\bx,\bwy)=\frac{1}{2} \left( Q(\bx+\bwy) - Q(\bx) - Q(\bwy) \right)$$
for the symmetric bilinear form associated with the quadratic form $Q$. Let $\bk \in \que^3$ with $\nu := Q(\bk) \neq 0$, let 
$$Y = \left\{ \bwy \in \que^3 : Q(\bk, \bwy) = 0 \right\},$$
so $\que^3 = \que \bk \oplus Y$. Let $q=Q|_Y$ be the restriction of $Q$ to $Y$ and $P(\bwy)=\nu(1-q(\bwy))$ for $\bwy\in Y$. Let $\bk',Y',q',\nu',P'$ be another such collection and let $\varphi:Y\to Y'$ be a $\que$-linear isomorphism such that
$$P(\bwy)\in\Sq \iff P'(\varphi(\bwy))\in\Sq\quad\text{for all }\bwy\in Y,$$
where $\Sq=\{r^2: r\in\que\}$, and $P(\bwy_0)\in\Sq\setminus\{0\}$ for some $\bwy_0\in Y$. Then $q'\circ\varphi=q$ and $\nu'/\nu\in\Sq\setminus\{0\}$.
\end{lem}

\proof
The bilinear form $Q(\bx,\bwy)$ has Gram matrix 
$$\begin{pmatrix} 0&0&-2\\0&1&0\\-2&0&0 \end{pmatrix}$$
of determinant $-4\neq0$, so $Q$ is nondegenerate. Any $\bx \in \que^3$ can be written as $\bx = x_1 \bk + \bwy$ with $\bwy \in Y$, thus
\begin{equation}
\label{Q_form}
Q(\bx) = \nu x_1^2 + q(\bwy),
\end{equation}
hence the form $q$ is nondegenerate as well. Then $\{\bwy \in Y : q(\bwy) = 1\}$ is a smooth conic, and $P(\bwy) = \nu(1-q(\bwy))$ is an absolutely irreducible polynomial of degree~$2$. The same holds for $\tilde P := P' \circ \varphi = \nu'(1-q' \circ \varphi)$. We claim that $\tilde P=r^2P$ for some $r\in\que^{\times}$. Let us prove this.

Fix a basis of $Y$ and write $\bwy = (y_1,y_2)$ for the coordinates of $\bwy \in Y$. First notice that $P(\bwy), \tilde P(\bwy) \in \que(y_1,y_2)$. If $\tilde P = cP$ with $c \in \que^{\times}$, then $cP(\bwy_0) \in \Sq$ by hypothesis, and since $P(\bwy_0) \in \Sq \setminus \{0\}$ we have $c \in \Sq$. Suppose $\tilde P$ is not a constant multiple of $P$ and let $s_0 \in \que^{\times}$ be such that $s_0^2 = P(\bwy_0) \in \Sq \setminus \{0\}$. Let 
$$K = \frak \left( \que[y_1,y_2,s]/ \left< s^2 - P(\bwy) \right> \right) = \que(\bwy) \left( \sqrt{P(\bwy)} \right)$$
be the function field of the quadratic surface 
$$S = \left\{ (\bwy,s) : s^2 = P(\bwy) \right\}.$$
Since $P,\tilde P$ are non-associate irreducible polynomials, $\tilde P$ is not a square in the function field $K$: if it were, then there would exist $a,b \in \que(y_1,y_2)$ such that 
$$\tilde P = (a+b\sqrt{P})^2 = a^2+b^2P + 2ab \sqrt{P} \in \que(y_1,y_2),$$
meaning that $a = 0$ or $b = 0$ since $1, \sqrt{P}$ are linearly independent over $\que(y_1,y_2)$; both of these options are not possible, since $\tilde P$ is irreducible and not an associate of $P$. The surface $S$ is smooth and has a rational point $(\bwy_0,s_0) = (y_1^0,y_2^0,s_0)$. Let $(y_1,y_2,s)$ be the coordinate functions on $S$ viewed as elements of $K$. Define
$$u = \frac{y_1-y_1^0}{s-s_0},\ w = \frac{y_2-y_2^0}{s-s_0},$$
then $y_1 = y_1(u,w)$, $y_2 = y_2(u,w)$, and $s = s(u,w)$ can be expressed as rational function in $u,w$, and thus $K = \que(u,w)$. Since $K$ has transcendence degree $2$ over $\que$, we have that $u,w$ are independent variables. Then 
$$s(u,w)^2 = P(y_1(u,w),y_2(u,w))$$
is an identity in $\que(u,w)$. Let $R(u,w) := \tilde P(y_1(u,w),y_2(u,w)) \in \que(u,w)$ be $\tilde P\in K$ expressed in the variables $u,w$.
Since $\tilde P$ is not a square in $K$, the polynomial 
$$x^2-R(u,w)$$
is irreducible over $\que(u,w)$. By Hilbert's Irreducibility Theorem,
the set
$$\R = \left\{ \bu \in \que^2 : R \text{ is defined at } \bu \text{ and } x^2 - R(\bu) \text{ is irreducible over } \que \right\}$$
is Zariski dense in $\que^2$. Hence, $\R$ contains a point $\bu_0 = (u_0,w_0)$ at which $y_1,y_2,s$ are also defined. Put
$\ba = (y_1(\bu_0), y_2(\bu_0)) \in Y$ and $s_{\ba} = s(u_0,w_0)\in \que$. Specializing the identity $s(u,w)^2 = P(y_1(u,w),y_2(u,w))$ gives $P(\ba) = s_{\ba}^2 \in \Sq$, while $\tilde P(\ba) = R(u_0,w_0) \notin \Sq$. This contradicts the hypothesis of the lemma.

Therefore, $\tilde P = cP$ for some constant $c \in \que$, and thus $c = r^2 \in \Sq$ by our argument above. Thus we have
$$\tilde P = \nu' - \nu' q' \circ \varphi = r^2 P = r^2\nu - r^2\nu q,$$
and so we must have $\nu'=r^2\nu$ and $\nu'\,q'\circ\varphi=r^2\nu\,q$, i.e. $q'\circ\varphi=q$. This completes the proof.
\endproof

\begin{prop} \label{angles1}Two lattices $L_1,L_2 \subset \real^2$ are commensurable if and only if $\A(L_1) = \A(L_2)$.
\end{prop}

\proof
If $L_1 \simeq L_2$, then $L_1$ is similar to a sublattice of $L_2$, and so $\A(L_1) \subseteq \A(L_2)$. Analogously, $\A(L_2) \subseteq \A(L_1)$, since $L_2$ is similar to a sublattice of $L_1$. Thus $\A(L_1) = \A(L_2)$.

Now assume that $\A(L_1) = \A(L_2)$. Let $\tau_1 = a_1+b_1i, \tau_2 = a_2 + b_2i \in \F$ be such that $L_1 \sim \Lambda_{\tau_1}$, $L_2 \sim \Lambda_{\tau_2}$. Then 
$$\A(L_1) = \A(\Lambda_{\tau_1}) = \A(L_2) = \A(\Lambda_{\tau_2}),$$
so we need to prove that $\Lambda_{\tau_1} \simeq \Lambda_{\tau_2}$. Let us write $f_1 = f_{\tau_1}$, $f_2 = f_{\tau_2}$, then Lemma~\ref{lem_B} implies that $f_1(\Omega) = f_2(\Omega)$. Since $\Omega$ spans $\que^3$ (Lemma~\ref{lem_C}(a)) and $f_1,f_2$ are $\que$-linear, $f_1(\que^3) = f_2(\que^3)$. Hence,
\begin{eqnarray*}
\delta(\Lambda_{\tau_1}) & = & \dim_{\que} \spn_{\que}\{1,a_1,|\tau_1|^2\} = \dim_{\que} f_1(\que^3) \\
& = & \dim_{\que} \spn_{\que}\{1,a_2,|\tau_2|^2\}  = \dim_{\que} f_2(\que^3) = \delta(\Lambda_{\tau_2}),
\end{eqnarray*}
and we write $\delta \in \{ 1,2,3 \}$ for this common value. We will consider these three possibilities one by one.
\smallskip

{\it Case $\delta=1$.} Then $a_i,|\tau_i|^2 \in \que$ for $i=1,2$, hence $\Lambda_{\tau_1}, \Lambda_{\tau_2}$ are arithmetic lattices and 
$$f_1(\que^3) = f_2(\que^3) = \que \left( \frac{1}{b_1} \right) = \que \left( \frac{1}{b_2} \right),$$
that is $b_1/b_2 \in \que^{\times}$. Therefore $\spn_{\que} \Lambda_{\tau_1} =\spn_{\que}\Lambda_{\tau_2}$, and thus $\Lambda_{\tau_1} \simeq \Lambda_{\tau_2}$ by Lemma~\ref{rational2}(ii).
\smallskip

{\it Case $\delta=3$.} Then $f_1(\que^3) = f_2(\que^3)$ is a $3$-dimensional $\que$-vector space, hence isomorphic to $\que^3$. Therefore, $f_1,f_2  : \que^3 \to f_1(\que^3)$ are $\que$-vector space isomorphisms. Define $M = f_2^{-1} \circ f_1 : \que^3 \to \que^3$, then $f_2 \circ M = f_1$ and $M(\Omega) = \Omega$. Thus, for every $\bxi \in \Omega$, $M(\bxi) \in \Omega$, and so
$$Q(M(\bxi)) = 1.$$
This means that the polynomial $Q(M(\bz)) - 1$ vanishes identically on $\Omega$, and thus on the surface $\{\bz \in \cee^3 : Q(\bz) =1 \}$ by Lemma~\ref{lem_C}(a). Since $Q(\bz)-1$ is irreducible, it must divide $Q(M(\bz)) - 1$, but they have the same degree. Hence,
$$Q(M(\bz)) - 1 = k(Q(\bz) - 1),$$
for some $k \in \que$. Since both polynomials have constant term equal to $-1$, we must have $k=1$, and thus $Q(M(\bz)) = Q(\bz)$.
\smallskip

{\it Case $\delta=2$.} Then $\ker f_1 = \que \bk$ and $\ker f_2 = \que \bk'$ are lines, and $\nu = Q(\bk) > 0$, $\nu' = Q(\bk') > 0$ by Lemma~\ref{lem_C}(c). Let $Y = \bk^{\perp}$, $Y' = \bk'^{\perp}$, and let $q,P,q',P'$ be as in Lemma~\ref{lem_D}. The restrictions $f_1|_Y$, $f_2|_{Y'}$ are injective with the same image, so 
$$\varphi=(f_2|_{Y'})^{-1} \circ (f_1|_Y) : Y \to Y'$$
is an isomorphism with $f_2 \circ \varphi = f_1$ on $Y$. For $\bxi\in\que^3$, write $\bxi = s\bk+\bxi_Y$ with $\bxi_Y\in Y$. Then $f_1(\bxi)=f_1(\bxi_Y)$ and $Q(\bxi) = s^2 \nu + q(\bxi_Y)$, by~\eqref{Q_form}. Hence, the coset $\bxi_Y+\que\bk$ meets $\Omega$ if and only if 
$$s^2\nu + q(\bxi_Y) = 1, \text{ for some } s \in \que.$$
This happens if and only if $P(\bxi_Y) = \nu(1-q(\bxi_Y))\in\Sq$. Thus
$$f_1(\Omega) = \left\{ f_1(\bwy) : \bwy \in Y,\ P(\bwy) \in \Sq \right\},$$
and analogously for $f_2$. Suppose $P(\bwy) \in \Sq$, then 
$$f_1(\bwy)\in f_1(\Omega) = f_2(\Omega),$$
so $f_1(\bwy) = f_2(\bet)$ for some $\bet \in \Omega$. Same as above, we can write $\bet = s\bk' + \bet_{Y'}$ for some $s \in \que$ and $\bet_{Y'} \in Y'$, then $f_2(\bet) = f_2(\bet_{Y'})$. Hence, we have
$$ f_2(\varphi(\bwy)) = f_1(\bwy) = f_2(\bet) = f_2(\bet_{Y'}) \in f_2(\Omega),$$
and since $f_2|_{Y'}$ is injective, we have $\varphi(\bwy) = \bet_{Y'}$. This implies that 
$$P'(\varphi(\bwy)) = P'(\bet_{Y'}) \in\Sq,$$
since $\bet \in \Omega$, as for $f_1$ above. By symmetry, we have that $P(\bwy)\in\Sq\iff P'(\varphi(\bwy))\in\Sq$. Since $\Omega$ spans $\que^3$, there is $\bxi = s\bk + \bxi_Y \in\Omega$ with $s \neq 0$. For such $\bxi$, we have $P(\bxi_Y) = (s\nu)^2 \neq 0$. Lemma~\ref{lem_D} now gives $q'\circ\varphi=q$ and $\nu'=\mu^{-2}\nu$ with $\mu\in\que^{\times}$. Define a $\que$-linear bijection $M$ by
$$M(s\bk+\bwy) = s\mu\bk'+\varphi(\bwy),$$
then
$$Q(M(s\bk+\bwy)) = s^2\mu^2\nu'+q'(\varphi(\bwy)) = s^2\nu+q(\bwy)=Q(s\bk+\bwy),$$
and 
$$f_2(M(s\bk+\bwy)) = f_2(\varphi(\bwy)) = f_1(\bwy) = f_1(s\bk+\bwy).$$
\medskip

Therefore, in both cases when $\delta = 2$ or $3$, we have a $\que$-linear map $M$ with $Q \circ M = Q$ and $f_2 \circ M = f_1$. By Lemma~\ref{lem_C}(b), $M^{-1} = \pm \rho(B)$ for some $B\in\GL_2(\que)$. Then $f_2(\bet) = f_1(M^{-1}\bet)$ for all $\bet$, that is,
$$\frac{\left< \bet,G_{\tau_2} \right>}{b_2} = \pm \frac{\left< \rho(B)\bet,G_{\tau_1} \right>}{b_1} = \frac{\pm 1}{b_1\det B} \left< \bet, B^{\top} G_{\tau_1} B \right>, \text{ for all }\bet \in \que^3.$$
Since 
$$\left< \bet,S \right> = \eta_1s_{11}+\eta_2s_{12}+\eta_3s_{22},$$
for any $\bet = (\eta_1,\eta_2,\eta_3)^{\top} \in \que^3$ and symmetric matrix $S = (s_{ij})_{1 \leq i, j \leq 2}$, this gives 
$$G_{\tau_2} = \beta B^{\top} G_{\tau_1} B \text{ with } \beta= \pm \frac{b_2}{b_1 \det B}.$$
Both Gram matrices $G_{\tau_1}$, $G_{\tau_2}$ are positive definite, so $\beta>0$, and Lemma~\ref{rational2}(iv), applied with $A_i = \begin{pmatrix} 1 & a_i \\ 0 & b_i \end{pmatrix}$, gives $\Lambda_{\tau_1} \simeq \Lambda_{\tau_2}$.
\endproof
\bigskip

\section{Local angle sets and arithmetic lattices}
\label{local}

In this section we discuss local angle sets in detail. We use the notation $D$, $G = \begin{pmatrix}g_1&g_2\\ g_2&g_3\end{pmatrix}$ and $\delta(L)$ introduced in~\eqref{Gram_choice} at the beginning of Section~\ref{arithmetic}.

We start by discussing the slope sets. Let $\bx = (x_1,x_2)^{\top} \in \real^2$. Throughout this section, we define $\bx^{\perp} = (-x_2,x_1)^{\top}$, so $\|\bx^{\perp}\|=\|\bx\|$. For each $\bx,\bwy \in \real^2$, define the \emph{oriented slope} of $\bwy$ over $\bx$ as
$$s_{\bx}(\bwy)=\frac{\bx^{\perp} \cdot \bwy}{\bx\cdot\bwy}=\frac{\det(\bx\ \bwy)}{\bx\cdot\bwy},$$
with $s_{\bx}(\bwy)=\infty$ if $\bx \cdot \bwy=0$. Then $|s_{\bx}(\bwy)|=\tan\theta(\bx,\bwy)$, and $s_{\bx}(\bwy)=-s_{\bwy}(\bx)$. For a lattice $L$ and a nonzero $\bx\in L$ define the \emph{slope set}
$$\s(L,\bx)=\{s_{\bx}(\bwy):\bwy\in L\setminus\{\bo\}\}\subset\real\cup\{\infty\}.$$
It contains $0=s_{\bx}(\bx)$. With the convention $\arctan(\infty)=\pi/2$ we have
$$\A(L,\bx)=\{\arctan|\alpha| : \alpha\in\s(L,\bx)\}.$$
Note that $\s(L,\bx)$ need not be symmetric under $\alpha\mapsto-\alpha$, so equality of angle sets is a priori weaker than equality of slope sets; this is addressed in Lemma~\ref{lem_compare}.

Let $\bx\in L$ be primitive (i.e., extendable to a basis of $L$), and choose $\bwy \in L$ so that $\det(\bx\ \bwy) = D > 0$, and let $G$ be the corresponding Gram matrix as in~\eqref{Gram_choice}. Any other admissible choice of $\bwy$ is $\bwy+k\bx$ with $k\in\zed$, which replaces $g_2$ by $g_2+kg_1$. Then define
$$\I(\bx)=g_1\que+g_2=\{qg_1+g_2 : q\in\que\}\subset\real,$$
which indeed depends only on $\bx$. Regarding $\real$ as a $\que$-vector space, $\I(\bx)$ is an affine \emph{line}, i.e. a translate of the one-dimensional subspace $g_1\que$. Two distinct lines meet in at most one point (either their direction spaces differ, or they are distinct translates of the same space), and two points $p\ne p'$ lie on exactly one line, namely $p+(p'-p)\que$.

\begin{lem} \label{lem_slope}
Let $\bx\in L$ be primitive. Then
$$\s(L,\bx)=\left\{\frac{D}{t} : t\in\I(\bx)\right\}\cup\{0\}=\left\{\frac{D}{\alpha\|\bx\|^2+\bx\cdot\bwy} : \alpha\in\que\right\}\cup\{0\},$$
where $D/0:=\infty$. In particular $\A(L,\bx)=\{0\}\cup\{\arctan(D/|t|) : t\in\I(\bx)\}$, and $\pi/2\in\A(L,\bx)$ if and only if $g_2\in g_1\que$.
\end{lem}

\begin{proof}
Since $\bx,\bwy$ is a basis of $L$, every nonzero $\bz \in L$ is $\bz=m\bx+n\bwy$ with $(m,n)\in\zed^2\setminus\{\bo\}$. Then $\bx^{\perp}\cdot\bz=n\det(\bx\ \bwy)=nD$ and $\bx\cdot\bz=mg_1+ng_2$. If $n=0$ then $s_{\bx}(\bz)=0$. If $n\ne0$ then
$$s_{\bx}(\bz)=\frac{nD}{mg_1+ng_2}=\frac{D}{(m/n)g_1+g_2},$$
and $m/n$ takes every rational value. For the last claim: $\pi/2\in\A(L,\bx)$ if and only if $0\in\I(\bx)$, which is true if and only if $g_2\in g_1\que$.
\end{proof}

\begin{rem} \label{link}
Lemma~\ref{lem_slope} can be read in the language of Section~\ref{arithmetic}. The computation leading to~\eqref{cot_bxi}, carried out with the basis $\bx,\bwy$ in place of $1,\tau$, shows that $\cot \theta(\bu,\bv) = |\langle \bxi,G \rangle|/D$ with $\bxi \in \Omega$ as in~\eqref{bxi}. For $\bu = \bx$ and $\bv = m\bx+n\bwy$ with $n \neq 0$ we get $\bxi = (m/n,1,0)$ and $\langle \bxi,G \rangle = (m/n)g_1+g_2 \in \I(\bx)$. Hence,
$$\I(\bx) = \left\{ \langle \bxi,G \rangle : \bxi \in \ell \right\}, \text{ where } \ell = \left\{ (q,1,0) : q \in \que \right\} \subset \Omega,$$
i.e., $\I(\bx)$ is the image of a line contained in $\Omega$ under the $\que$-linear map $\bxi \mapsto \langle \bxi,G \rangle$. This is why $\I(\bx)$ is an affine line, and only the geometry of such lines is needed below.
\end{rem}

\begin{lem} \label{lem_compare}
Let $\bx,\bw\in L$ be primitive, and let $\I(\bx)=g_1\que+g_2$, $\I(\bw)=h_1\que+h_2$, where $h_1=\|\bw\|^2$.
\begin{enumerate}[(a)]
\item $\s(L,\bx)=\s(L,\bw)$ if and only if $\I(\bx)=\I(\bw)$, and $\s(L,\bx)=-\s(L,\bw)$ if and only if $\I(\bx)=-\I(\bw)$.
\item $\A(L,\bx)=\A(L,\bw)$ if and only if $\s(L,\bx)=\pm\s(L,\bw)$ if and only if $\I(\bx)=\pm\I(\bw)$. In particular, if $\A(L,\bx)=\A(L,\bw)$ then $\|\bw\|^2/\|\bx\|^2\in\que$.
\item $\A(L,\bx)$ is infinite. If $\A(L,\bx)\ne\A(L,\bw)$, then $\#\left(\A(L,\bx)\cap\A(L,\bw)\right)\le3$; and if $\s(L,\bx)\neq\s(L,\bw)$, then $\#\left((\s(L,\bx)\cap\s(L,\bw))\setminus\{0\}\right)\le1$.
\end{enumerate}
\end{lem}

\begin{proof}
(a) By Lemma~\ref{lem_slope}, $\s(L,\bx)\setminus\{0\}$ is the image of $\I(\bx)$ under the injective map $t\mapsto D/t$ from $\real$ to $\real^{\times} \cup \{\infty\}$, and $-\s(L,\bw)\setminus\{0\}$ is the image of $-\I(\bw)$ under the same map.
\smallskip

(b) The second equivalence follows from part (a). The implication from $\I(\bx)=\pm\I(\bw)$ to $\A(L,\bx)=\A(L,\bw)$ follows from Lemma~\ref{lem_slope}. Conversely, suppose that $\A(L,\bx)=\A(L,\bw)$. Since $|t|\mapsto\arctan(D/|t|)$ is injective on $[0,\infty)$, Lemma~\ref{lem_slope} gives 
$$\{|t| : t\in\I(\bx)\}=\{|t| : t\in\I(\bw)\},$$ 
in other words
$$\I(\bx)\cup-\I(\bx)=\I(\bw)\cup-\I(\bw).$$ 
Hence, the infinite line $\I(\bx)$ lies in $\I(\bw)\cup-\I(\bw)$, so it contains two distinct points of one of the lines $\pm\I(\bw)$, thus equals that line. Finally, if $\I(\bx)=\pm\I(\bw)$, then the direction spaces agree: $g_1\que=h_1\que$, so $\|\bw\|^2/\|\bx\|^2=h_1/g_1\in\que$.
\smallskip

(c) The map $t\mapsto|t|$ is at most $2$-to-$1$ on the infinite set $\I(\bx)$, so $\A(L,\bx)$ is infinite. If $\I(\bx)\ne\I(\bw)$, then $\I(\bx)\cap\I(\bw)$ has at most one point, which gives the statement about slope sets. If $\A(L,\bx)\neq\A(L,\bw)$, then $\I(\bx)\ne\pm\I(\bw)$ by part~(b). A nonzero angle $\arctan(D/r)$ common to both sets has $r=|t|=|s|$ with $t\in\I(\bx)$, $s\in\I(\bw)$, so $t\in\I(\bx)\cap\I(\bw)$ or $t\in\I(\bx)\cap-\I(\bw)$. Each intersection has at most one point, so there are at most two such angles, plus the angle $0$.
\end{proof}

For linearly independent primitive $\bx,\bw\in L$ choose $\bwy,\bz$ so that $\bx,\bwy$ and $\bw,\bz$ are bases of $L$ with $\det(\bx\ \bwy) = \det(\bw\ \bz) = D > 0$. Then $\begin{pmatrix}\bw&\bz\end{pmatrix} = \begin{pmatrix}\bx&\bwy\end{pmatrix}Z$ with
\begin{equation}
\label{Z_matrix}
Z=\begin{pmatrix}m&k\\ n&l\end{pmatrix}\in\SL_2(\zed),\ \bw=m\bx+n\bwy,\ n \neq 0,
\end{equation}
and the Gram matrix $H=\begin{pmatrix}h_1&h_2\\ h_2&h_3\end{pmatrix}$ of $\bw,\bz$ equals $Z^{\top}GZ$, i.e.
\begin{equation}
\label{gram_change}
h_1=m^2g_1+2mng_2+n^2g_3,\ h_2=mkg_1+(ml+kn)g_2+nlg_3 .
\end{equation}
Put
\begin{equation}
\label{u12}
u_1=\frac{2mg_2+ng_3}{g_1},\ u_2=\frac{2kg_2+lg_3}{g_1}.
\end{equation}
Notice that $ml=kn+1$, and thus $ml+kn+1=2ml$. Then \eqref{gram_change} can be rewritten as
\begin{equation}
\label{gram_slopes}
\frac{h_1}{g_1}=m^2+n\,u_1,\ h_2-g_2=mkg_1+n\,u_2g_1,\ h_2+g_2=mkg_1+l\,u_1g_1 .
\end{equation}

\begin{lem} \label{lem_delta_1}
Let $\bx,\bw\in L$ be linearly independent primitive vectors. Then we have $\s(L,\bx)=\s(L,\bw)$ if and only if $\delta(L)=1$, i.e.\ $L$ is an arithmetic lattice.
\end{lem}

\begin{proof}
Suppose $\delta(L)=1$. Then $g_1,g_2,g_3$ all lie in $g_1\que$, and so do $h_1,h_2$ by \eqref{gram_change}. As $h_1\ne0$, $h_1\que=g_1\que$, and $\I(\bx)=g_1\que=\I(\bw)$; now apply Lemma~\ref{lem_compare}(a).

Conversely, suppose $\s(L,\bx)=\s(L,\bw)$, i.e.\ $g_1\que+g_2=h_1\que+h_2$. Then we have equality of the difference sets
$$\I(\bx) - \I(\bx) = g_1\que = \I(\bw) - \I(\bw) = h_1\que,$$
and so $h_1\in g_1\que$. Moreover, $h_2 \in \I(\bw) = \I(\bx)$, so $h_2 = g_1q + g_2$ for some $q \in \que$, i.e.\ $h_2 - g_2 \in g_1\que$.
Combining this observation with \eqref{gram_slopes} and the fact that $n \in \zed \setminus \{0\}$, we have $u_1\in\que$ and $u_2\in\que$. Now
$$\begin{pmatrix}2m&n\\ 2k&l\end{pmatrix}\begin{pmatrix}g_2/g_1\\ g_3/g_1\end{pmatrix}=\begin{pmatrix}u_1\\ u_2\end{pmatrix},$$
and the matrix on the left hand side of this equation has determinant $2(ml-kn)=2$, so it is invertible over $\que$. Hence, $g_2/g_1,g_3/g_1\in\que$, i.e.\ $\delta(L)=1$.
\end{proof}

\begin{lem} \label{lem_delta_2}
Let $\bx,\bw\in L$ be linearly independent primitive points, with notation as above. Then, with $u_1$ as in~\eqref{u12},
$$\s(L,\bx)=-\s(L,\bw)\iff u_1= \frac{2mg_2+ng_3}{g_1} \in \que .$$
Consequently:
\begin{enumerate}[(a)]
\item if $\s(L,\bx)=-\s(L,\bw)$ for some independent primitive $\bx,\bw$, then $\delta(L)\le2$;
\item if $\delta(L)=1$, then $\s(L,\bx) = -\s(L,\bx) = \s(L,\bw) = -\s(L,\bw)$ for all primitive $\bx,\bw$;
\item if $\delta(L)\ge2$ and $\bx,\bwy$ is a basis as above, then $\s(L,\bx)\ne-\s(L,\bw)$ for $\bw=\bwy$ or for $\bw=\bx+\bwy$;
\item if $\delta(L)=2$, then for a primitive $\bx$ there is an independent primitive $\bw$ with $\s(L,\bx)=-\s(L,\bw)$ if and only if $g_2\notin g_1\que$, i.e.\ if and only if $\pi/2\notin\A(L,\bx)$;
\item if $\delta(L)=2$, there exists a primitive $\bx\in L$ with $g_2\notin g_1\que$.
\end{enumerate}
\end{lem}

\begin{proof}
Lemma~\ref{lem_compare}(a) implies that $\s(L,\bx) = -\s(L,\bw)$ if and only if $\I(\bx) = -\I(\bw)$, i.e.,
$$g_1\que+g_2 =  -(h_1\que+h_2) = h_1\que - h_2.$$ 
This is equivalent to saying that $h_1\in g_1\que$ and $h_2+g_2\in g_1\que$. By \eqref{gram_slopes}, this is equivalent to
$$\frac{h_1}{g_1} = m^2+nu_1 \in \que \text{ and } h_2 + g_2 = g_1(mk+lu_1) \in g_1\que.$$
Since $m,n \in \zed$ and $n \neq 0$, this, in turn, is equivalent to
$$u_1 = \frac{1}{n} \left( \frac{h_1}{g_1} - m^2 \right) \in \que,$$
establishing the equivalence.
\smallskip

(a) The equivalence above implies that 
$$\s(L,\bx)=-\s(L,\bw) \iff u_1 \in \que,$$ 
meaning that
$$2mg_2+ng_3 - u_1g_1 = 0$$
has a nontrivial solution $m, n, u_1 \in \que$. Thus $g_1,g_2,g_3$ are $\que$-linearly dependent, and so $\delta(L) \leq 2$.
\smallskip

(b) If $\delta(L) = 1$, then $g_2, g_3 \in g_1\que$, and so $u_1 \in \que$. Thus, $\s(L,\bx)=-\s(L,\bw)$. On the other hand, Lemma~\ref{lem_delta_1} implies that $\s(L,\bx)=\s(L,\bw)$, and so we have
$$\s(L,\bx) = -\s(L,\bw) = -\s(L,\bx) = \s(L,\bw).$$
\smallskip

(c) If $\bw=\bwy$, then we have $(m,n)=(0,1)$ in~\eqref{Z_matrix} and so $u_1 = g_3/g_1$ by its definition. If $\bw = \bx+\bwy$, then we have $(m,n)=(1,1)$ in~\eqref{Z_matrix} and so $u_1 = (2g_2+g_3)/g_1$, again by its definition. If $\s(L,\bx)=-\s(L,\bw)$, then $u_1 \in \que$. If we assume that this is the case for both, $\bw = \bwy$ and $\bw = \bx+\bwy$, then we have $g_2/g_1, g_3/g_1 \in \que$, hence $\delta(L) = 1$. This contradicts the assumption that $\delta(L) \geq 2$, thus $\s(L,\bx) \neq -\s(L,\bw)$ for at least one of the choices of $\bw = \bwy$ or $\bw = \bx+ \bwy$.
\smallskip

(d) Let $rg_1+tg_2+sg_3=0$ be the unique (up to scalars) rational relation, scaled so that $s,t\in\zed$ are coprime (if $s$ or $t$ is $0$, we take the other one to be $1$; $s=t=0$ is impossible). The rational pairs $(n,m')$ with $m'g_2+ng_3\in g_1\que$ form the one-dimensional space $\que \begin{pmatrix} s \\ t \end{pmatrix}$, since $\delta(L) = 2$ so $g_2,g_3$ are not both in $g_1\que$. Thus, $u_1\in\que$ with $n\ne0$ and $m'=2m$ is possible if and only if $s\ne0$; and $s=0$ means exactly $g_2\in g_1\que$. If $s\neq0$, take 
$$(n,m)  =  \left\{ \begin{array}{ll}
(s,t/2) & \mbox{if $2 \mid t$,} \\
(2s,t) & \mbox{if $2 \nmid t$}.
\end{array}
\right.$$
In both cases $m,n$ are coprime integers, so $\bw=m\bx+n\bwy$ is primitive and linearly independent with $\bx$, and 
$$2mg_2+ng_3=\lambda(tg_2+sg_3)=-\lambda rg_1 \text{ with } \lambda\in\{1,2\}.$$
This means that $u_1 = -\lambda r \in \que$, hence  $\s(L,\bx)=-\s(L,\bw)$ by the first statement of the lemma. The last equivalence follows from Lemma~\ref{lem_slope}.
\smallskip

(e) Let $\bx,\bwy$ be a basis. If $g_2\notin g_1\que$ we are done, so suppose $g_2=\kappa g_1$ with $\kappa\in\que$. Then $g_3 \notin g_1\que$, so $g_1,g_3$ are $\que$-linearly independent. Both vectors 
$$\bx'=\bx+\bwy \text{ and } \bx''=\bx+2\bwy$$
are primitive and complete to bases with $\bwy$. We have 
\begin{eqnarray*}
& \|\bx'\|^2=(1+2\kappa)g_1+g_3,\ \bx'\cdot\bwy=\kappa g_1+g_3,\\
& \|\bx''\|^2=(1+4\kappa)g_1+4g_3,\ \bx''\cdot\bwy=\kappa g_1+2g_3.
\end{eqnarray*}
If $\bx'\cdot\bwy\in\|\bx'\|^2\que$, comparing coefficients of $g_3$ gives the factor $1$ and then $\kappa=1+2\kappa$, i.e.\ $\kappa=-1$; if $\bx''\cdot\bwy\in\|\bx''\|^2\que$, the factor is $1/2$ and $\kappa=(1+4\kappa)/2$, i.e.\ $\kappa=-1/2$. Both cannot hold, so either $\bx'\cdot\bwy \notin \|\bx'\|^2\que$ or $\bx''\cdot\bwy\notin\|\bx''\|^2\que$. Hence, at least one of the bases $\bx',\bwy$ or $\bx'',\bwy$ gives a Gram matrix with $g_2 \notin g_1\que$, i.e.\ $\bx'$ or $\bx''$ is the required primitive vector.
\end{proof}

\begin{thm} \label{thm_local}
Let $L$ be a planar lattice.
\begin{enumerate}[(1)]
\item The following are equivalent: 
\begin{enumerate}[(i)]
\item $\delta(L)=1$,
\item $\A(L,\bx)=\A(L)$ for every primitive $\bx\in L$,
\item $\A(L,\bx)=\A(L)$ for some primitive $\bx\in L$. 
\end{enumerate}
If these equivalent conditions hold, we have
$$\A(L)=\left\{\frac{\pi}{2}\right\}\cup\left\{\arctan\left(\frac{\det(L)}{\lambda_1(L)^2}|\alpha|\right) : \alpha\in\que\right\}.$$
\item Suppose $\delta(L)=2$ and let $\bx\in L$ be primitive. Then there is a primitive $\bw$ linearly independent from $\bx$ with $\A(L,\bx)=\A(L,\bw)$ if and only if $\pi/2\notin\A(L,\bx)$, i.e.\ if and only if $\bx$ has no orthogonal vector in $L$. For every primitive $\bx$ there is also a primitive $\bw$, linearly independent from $\bx$, with $\A(L,\bx)\neq\A(L,\bw)$.
\item $\delta(L)=3$ if and only if $\A(L,\bx)\ne\A(L,\bw)$ for all linearly independent primitive $\bx,\bw\in L$.
\end{enumerate}
\end{thm}

\begin{proof}
Recall that $\A(L)=\bigcup\A(L,\bx)$ over primitive $\bx$, and that $\A(L,\bx)=\A(L,\bw)$ if and only if $\s(L,\bx)=\pm\s(L,\bw)$ by Lemma~\ref{lem_compare}(b).
\smallskip

(1) (i) $\Rightarrow$ (ii): by Lemma~\ref{lem_delta_2}(b) all local angle sets coincide, hence equal $\A(L)$. (ii) $\Rightarrow$ (iii) is clear. (iii) $\Rightarrow$ (i): let $\A(L,\bx)=\A(L)$ and let $\bw$ be any primitive vector. Then $\A(L,\bw)\subseteq\A(L,\bx)$. If $\A(L,\bw)\ne\A(L,\bx)$, then by Lemma~\ref{lem_compare}(c) $\A(L,\bw)=\A(L,\bw)\cap\A(L,\bx)$ has at most three elements, contradicting infiniteness. So $\A(L,\bw)=\A(L,\bx)$ for every primitive $\bw$, and Lemma~\ref{lem_compare}(b) gives $\|\bw\|^2/\|\bx\|^2\in\que$. Taking a basis $\bx,\bwy$ and $\bw=\bwy$, $\bw=\bx+\bwy$ gives 
$$g_3/g_1\in\que \text{ and } (g_1+2g_2+g_3)/g_1\in\que,$$ 
hence $g_2/g_1\in\que$, i.e.\ $\delta(L)=1$. To prove the formula for the global angle set $\A(L)$, notice that $\delta(L)=1$ implies $\I(\bx)=g_1\que$. Then, by Lemma~\ref{lem_slope}, 
$$\A(L,\bx)=\{\pi/2\}\cup\{\arctan(|\alpha|):\alpha\in(D/g_1)\que\}.$$ 
Finally $g_1\que=\lambda_1(L)^2\que$, because all squared norms of vectors of $L$ lie in $g_1\que$.
\smallskip

(2) Assume $\delta(L)=2$, then $\s(L,\bx) \neq \s(L,\bw)$ for any two linearly independent primitive vectors $\bx,\bw$ by Lemma~\ref{lem_delta_1}. Hence, $\A(L,\bx)=\A(L,\bw)$ if and only if $\s(L,\bx)=-\s(L,\bw)$, by Lemma~\ref{lem_compare}(b). Now, Lemma~\ref{lem_delta_2}(d) states that such a pair $\bx,\bw$ exists if and only if $\pi/2\notin\A(L,\bx)$. Finally, Lemma~\ref{lem_delta_2}(c) implies that for every primitive $\bx$ there is a vector $\bw$ such that $\s(L,\bx) \neq -\s(L,\bw)$, thus $\A(L,\bx) \neq \A(L,\bw)$.
\smallskip

(3) Suppose $\delta(L)=3$. Notice that $\s(L,\bx)=\s(L,\bw)$ would give $\delta(L)=1$ by Lemma~\ref{lem_delta_1}, and $\s(L,\bx)=-\s(L,\bw)$ would give $\delta(L)\leq 2$ by Lemma~\ref{lem_delta_2}(a). Thus, all local angle sets of linearly independent vectors must be different. In the opposite direction, suppose $\A(L,\bx)\ne\A(L,\bw)$ for all linearly independent primitive $\bx,\bw\in L$. Then $\delta(L) \neq 1$ by part (1) above. If $\delta(L)=2$, Lemma~\ref{lem_delta_2}(e) and~(d) give linearly independent primitive $\bx,\bw$ with $\A(L,\bx)=\A(L,\bw)$. Thus, we must have $\delta(L)=3$.
\end{proof}

\begin{rem}
Notice that in part~(2) the condition $\pi/2 \notin \A(L,\bx)$ cannot be dropped: for $L=\zed(1,0)+\zed(0,\pi)$ we have $\delta(L)=2$, and for $\bx=(1,0)$ every primitive $\bw=(m,n\pi)$ independent of $\bx$ has $\|\bw\|^2/\|\bx\|^2=m^2+n^2\pi^2\notin\que$, so $\A(L,\bx)\ne\A(L,\bw)$ for all such $\bw$.
\end{rem}
\medskip

\proof[Proof of Theorem~\ref{angles}] The first statement is Proposition~\ref{angles1}. For the second statement, every nonzero $\bx \in L$ is of the form $\bx = k\bx_0$ for some primitive point $\bx_0 \in L$ and a nonzero integer $k$. Hence, $\theta(k\bx_0,\bwy) = \theta(\bx_0,\bwy)$ for every $\bwy \in L \setminus \{\bo\}$, so $\A(L,\bx) = \A(L,\bx_0)$. Therefore, property~\eqref{angle_prop} is equivalent to condition~(ii) of Theorem~\ref{thm_local}(1), which is equivalent to $\delta(L) = 1$. As noted in Section~\ref{arithmetic}, $\delta(L) = 1$ if and only if $L$ is arithmetic.
\endproof
\bigskip

\section{Consequences for elliptic curves}
\label{elliptic}

We briefly summarize what Proposition~\ref{angles1} and Theorem~\ref{thm_local} say about elliptic curves. For an elliptic curve $E = \cee/L$, let $\A(E) := \A(L)$, and call $\A(L,\omega)$ the local angle set of a primitive period $\omega \in L$. These sets do not change if $L$ is replaced by $\alpha L$ with $\alpha \in \cee^{\times}$, so they are well defined, and $\A(E) = \A(\bar{E})$, where $\bar{E} = \cee/\overline{L}$ is the complex conjugate curve. By the discussion preceding Lemma~\ref{ind_equal}, Proposition~\ref{angles1} becomes:

\begin{cor} \label{ell_global} Two elliptic curves $E$, $E'$ satisfy $\A(E) = \A(E')$ if and only if $E'$ is isogenous to $E$ or to $\bar{E}$.
\end{cor}

Whether the two isogeny classes in Corollary~\ref{ell_global} coincide is governed by the rational dimension. Recall that $\delta(\Lambda_{\tau}) = 1$ if and only if $a, |\tau|^2 \in \que$ (Lemma~\ref{lem_arith}), i.e., if and only if $\tau$ is imaginary quadratic, i.e., if and only if $E_{\tau}$ has complex multiplication (CM). The following lemma extends the observation of~\cite{vr} (Section~4) that a virtually rectangular curve $E_{\tau}$ is isogenous to $E_{-\bar{\tau}} = \bar{E}_{\tau}$.

\begin{lem} \label{ell_conj} Let $\tau = a+bi \in \hyp$. Then $E_{\tau}$ is isogenous to $\bar{E}_{\tau}$ if and only if $\delta(\Lambda_{\tau}) \leq 2$.
\end{lem}

\proof
Let $V_{\tau} = \que + \que\tau$. An isogeny $\bar{E}_{\tau} \to E_{\tau}$ is $z \mapsto \lambda z$ with $\lambda \in \cee^{\times}$ and $\lambda\overline{\Lambda_{\tau}} \subseteq \Lambda_{\tau}$. Up to multiplication by a positive integer, such $\lambda \neq 0$ must satisfy the condition $\lambda\overline{V_{\tau}} \subseteq V_{\tau}$. If this is the case, then $\lambda = \lambda \cdot 1 = p + s\tau$ for some rational nonzero coefficients $p$ and $q$. Then we have $\lambda\bar{\tau} = (2pa + s|\tau|^2) - p\tau \in V_{\tau}$, which gives 
$$2pa + s|\tau|^2 \in \que,$$
a nontrivial rational relation satisfied by $1$, $a$, $|\tau|^2$. Thus, $\delta(\Lambda_{\tau}) \leq 2$.

Conversely, if $k_1 + k_2a + k_3|\tau|^2 = 0$ with $(k_1,k_2,k_3) \neq \bo$, then $\lambda = k_2/2 + k_3\tau \neq 0$ satisfies $\lambda \in V_{\tau}$ and $\lambda\bar{\tau} = -k_1 - (k_2/2)\tau \in V_{\tau}$. Hence, $\lambda\overline{V_{\tau}} \subseteq V_{\tau}$, and thus multiplication by $\lambda$ is an isogeny.
\endproof

Thus $\delta = 1$, $2$, $3$ correspond to CM curves, curves without CM that are isogenous to their conjugates, and curves that are not isogenous to their conjugates, respectively. In the last case, the angle set does not distinguish the two different isogeny classes of $E$ and $\bar{E}$; for instance, this happens for $\tau = \sqrt{2} + \pi i$, since $1, \sqrt{2}, 2 + \pi^2$ are linearly independent over $\que$. Theorem~\ref{thm_local} now reads as follows.

\begin{cor} \label{ell_local} Let $E = \cee/L$ be an elliptic curve.
\begin{enumerate}[(1)]
\item $E$ has CM if and only if all primitive periods of $E$ have the same local angle set, which is then $\A(E)$, and if and only if the local angle set of some primitive period is equal to $\A(E)$.
\item Suppose that $E$ has no CM but is isogenous to $\bar{E}$. Then a primitive period $\omega$ has the same local angle set as some primitive period $\omega' \notin \real\omega$ if and only if $\omega$ is not orthogonal to any nonzero period of $E$. Every primitive period has such a partner if and only if $E$ is not isogenous to any elliptic curve with real $j$-invariant.
\item $E$ is not isogenous to $\bar{E}$ if and only if any two primitive periods $\omega, \omega'$ with $\omega' \notin \real\omega$ have different local angle sets.
\end{enumerate}
\end{cor}

\proof
Parts (1), (3) and the first statement of (2) are Theorem~\ref{thm_local} combined with Lemma~\ref{ell_conj}. For the second statement of (2), note that a primitive period orthogonal to some nonzero period exists if and only if $L$ contains two orthogonal nonzero vectors, i.e., if and only if $L$ is virtually rectangular, and apply Theorem~1.4 of~\cite{vr}.
\endproof

\bigskip

\noindent
{\bf AI declaration:} The authors used AI (Claude by Anthropic, Sonnet 5.5 and Opus 5.5) to discuss, verify and improve some of the arguments. All mathematical arguments, proofs, and computations were independently verified by the authors, who assume full responsibility for the entire contents of this paper.
\bigskip

\bibliographystyle{plain}  

\end{document}